\documentclass[11pt]{article}
\usepackage{graphicx}
\usepackage{amsmath}
\usepackage{tikz} 
\usepackage{wrapfig} 
\usepackage{amssymb} 
\usepackage[margin=1in]{geometry}
\usepackage[colorlinks]{hyperref}
\usepackage{enumitem}
\usepackage{titlesec}
\usepackage{cite}
\usepackage{setspace}
\usepackage{fancyhdr}
\usepackage{booktabs}
\usepackage{lipsum}   
\usepackage{lastpage}
\usepackage{etoolbox} 
\usepackage{amsthm}
\usepackage{tikz}
\usepackage{caption}
\usepackage{subcaption}
\usepackage{cleveref}
\usepackage{tikz-cd}
\usepackage{todonotes}

\numberwithin{equation}{section}

\hypersetup{colorlinks=true,linkcolor=red,citecolor=blue,urlcolor=magenta}

\usepackage[labelfont=bf, textfont=bf]{caption} 

\newtheorem*{maintheorem}{Main Theorem}
\newtheorem{theorem}{Theorem}[section]
\newtheorem{lemma}[theorem]{Lemma}
\newtheorem{corollary}[theorem]{Corollary}
\newtheorem{proposition}[theorem]{Proposition}

\theoremstyle{definition}
\newtheorem{definition}[theorem]{Definition}
\newtheorem{question}[theorem]{Question}
\newtheorem{Observation}[theorem]{Observation}

\let\oldcite\cite
\renewcommand{\cite}[1]{\textup{\!\!\oldcite{#1}}}

\usepackage{xcolor}
\usepackage{changes}

\definechangesauthor[name={Proposed Revision},color=blue]{MS}
\definechangesauthor[name={Proposed Revision},color=teal]{SS}

\setaddedmarkup{\textcolor{blue}{#1}}
\setdeletedmarkup{\textcolor{red}{\sout{#1}}}

\begin{document}

\title{A Characterization of Normal $4$-pseudomanifold with $g_2=3$}
\author{Biplab Basak$^{1}$, and Mangaldeep Saha}

\date{\today}
\maketitle
\vspace{-10mm}

\begin{center}
\noindent {\small Department of Mathematics IIT Delhi, Hauz Khas, New Delhi 110016$^2$.}

\footnotetext[1]{Corresponding author}

\footnotetext[2]{{\em E-mail addresses:}
\href{mailto:Biplab.Basak@maths.iitd.ac.in}
{Biplab.Basak@maths.iitd.ac.in} (B. Basak),
\href{mailto:Mangaldeep.Saha@maths.iitd.ac.in}
{Mangaldeep.Saha@maths.iitd.ac.in} (M. Saha).}

\medskip
	
\end{center}
	
\hrule

\begin{abstract}
Characterizing face-number-related invariants, such as $g_2$, for a given class of normal pseudomanifolds has been a central topic in combinatorial topology. In this direction, Kalai (1987) first characterized normal $d$-pseudomanifolds with $g_2 = 0$ for $d \ge 3$. Later, characterizations for $g_2 = 1$ and $g_2 = 2$ were established by Nevo and Novinsky (2011) and Zheng (2018), respectively, for $d \ge 3$. Zheng observed that for all $d \ge 3$, there are triangulations of $S^{d-3} \star \mathbb{RP}^2$ with $g_2 = 3$, and asked whether this is the only non-spherical topology possible when $g_2(\Delta) = 3$. Furthermore, Basak and Swartz (2020) gave an affirmative answer for $d=3$ by characterizing normal $3$-pseudomanifolds with $g_2 = 3$. Subsequently, this classification was extended up to $g_2 \le 5$ for normal $3$-pseudomanifolds by Basak and Gupta (2024).

Continuing this line of research, in this article, we characterize normal $4$-pseudomanifolds with $g_2 = 3$, thereby providing an affirmative answer to Zheng's question for $d=4$. To achieve this, we use the concepts of  vertex folding, edge folding, triangle folding and double fold suspension. Using these combinatorial operations, we establish that if $\Delta$ is a normal $4$-pseudomanifold with $g_2 = 3$ containing singular vertices, then $\Delta$ is a double fold suspension of a triangulation of $\mathbb{RP}^2$. In case $\Delta$ contains no sigular vertices, then $\Delta$ is a $4$-shpere whose combinatorial characterization is known by
Basak and Sarkar (2024).
\end{abstract}

\noindent {\small {\em MSC 2020\,:}  Primary 05E45; Secondary 05C30, 57Q15, 57Q25.
	
\noindent {\em Keywords:} Normal pseudomanifolds, $f$-vector, Vertex folding, Edge folding, Triangle folding.}

\section{Introduction}
Triangulations provide a combinatorial and algorithmic framework for investigating the structure of topological spaces. Normal pseudomanifolds form a natural generalization of triangulated manifolds by allowing singularities while preserving essential connectivity properties. Their combinatorial invariants, particularly the $g$-vector, provide essential tools for studying $f$-vectors.

A major breakthrough in this direction is the $g$-conjecture \cite{McMullen1971}, which provides a detailed classification of the $f$-vectors of simplicial polytopes and characterizes the possible $f$-vectors of simplicial complexes. In \cite{Stanley}, Stanley proved that the non-negativity of the $g$-vector is a necessary condition for the $f$-vector of a simplicial $d$-polytope. The sufficiency of the conjectured conditions was subsequently established by Billera and Lee in \cite{Billera1980, Billera1981}. This motivates the study of how the $g$-values of a general simplicial complex $\Delta$ are related to its geometric structure. In particular, $g_1(\Delta)=0$ if and only if $\Delta$ is a simplex. 

Several important classification results have been obtained by studying $g_2$, of the $g$-vector. The $g_2$-invariant has a natural linear-algebraic interpretation as the dimension of the kernel of the transpose of the generic rigidity matrix. Its importance is further reflected in a result of \cite{Swartz2008}, which shows that, in any fixed dimension, only finitely many combinatorial manifolds exist up to PL-homeomorphism with an upper bound on $g_2$. In addition, several structural results concerning homology manifolds and normal pseudomanifolds can be found in \cite{Swartz2009}. Furthermore, the Lower Bound Theorem (LBT), which asserts the non-negativity of $g_2$ for simplicial convex polytopes, was established by Barnette in \cite{Barnette1, Barnette2}. Corresponding lower-bound results for triangulated manifolds in dimensions $3$ and $4$ were obtained by Walkup in \cite{Walkup}. Subsequently, Kalai, using generic rigidity theory in \cite{Kalai}, extended these results to a broader class of normal pseudomanifolds of dimension at least $3$. In particular, the inequality $g_2(\Delta)\geq 0$ holds for every finite triangulation of a connected, closed $d$-manifold with $d\geq 2$. Moreover, the non-negativity of $g_2$ for all normal pseudomanifolds of dimension at least $3$ was established in \cite{BagchiDatta, Fogelsanger, Gromov86}. Motivated by the LBT, McMullen and Walkup \cite{McMullenWalkup} formulated the Generalized Lower Bound Conjecture (GLBC) for simplicial $d$-polytopes. Stanley \cite{Stanley} established the inequality part of the conjecture, while Murai and Nevo \cite{MuraiNevo} subsequently characterized the equality case. These results show that $g_k(\Delta)\geq 0$ for every simplicial $d$-polytope $\Delta$. Moreover, when $d\geq 2k$, equality $g_k(\Delta)=0$ holds if and only if $\Delta$ is $(k-1)$-stacked.

Following Kalai's work \cite{Kalai}, the invariant $g_2$ has played a fundamental role in the study and classification of normal pseudomanifolds. In particular, Walkup and Kalai established the following characterization of normal $d$-pseudomanifolds with $g_2=0$.

\begin{proposition}\cite{Walkup, Kalai}\label{g_2=0}
Let $\Delta$ be a normal $d$-pseudomanifold, where $d\geq 3$. Then $g_2(\Delta)=0$ if and only if $\Delta$ is a triangulated $d$-sphere and is isomorphic to the boundary complex of a stacked $(d+1)$-polytope.
\end{proposition}

Subsequently, Nevo and Novinsky \cite{NevoNovinsky} classified normal $d$-pseudomanifolds for the case $g_2=1$, and Zheng \cite{Zheng} extended this classification to the case $g_2=2$. In both cases, the resulting complexes are polytopal spheres. 

\begin{proposition} [{\cite{NevoNovinsky}, Theorem $1.3$}]\label{g_2=1} 
Let $d \geq 3$, and let $\Delta$ be the normal $d$-pseudomanifold without missing facets. Assume that $g_2(\Delta)=1$. Then $\Delta$ is combinatorially isomorphic to either the join of the boundary complexes of two simplices whose dimensions add up to $(d+1)$ (each simplex is of dimension at least $2$), or the join of a cycle and the boundary complex of a $(d-1)$-simplex.    
\end{proposition}

\begin{proposition} [{\cite{Zheng}, Theorem $5.3$}]\label{g_2=2}
Let $d \geq 3$, and let $\Delta$ be the normal $d$-pseudomanifold without missing facets. Assume that $g_2(\Delta)=2$. Then $\Delta$ can be obtained from a polytopal $d$-sphere with $g_2 = 0$ or $1$ by centrally retriangulating along some stacked subcomplex.
\end{proposition}

For $d\geq 3$, normal $d$-pseudomanifolds have been characterized for $g_2\leq 2$. In \cite{BasakSwartz}, Basak and Swartz classified normal $3$-pseudomanifolds with $g_2=3$. They also introduced the notions of vertex folding and edge folding, along with the concept of a relatively $g_2$-minimal normal $d$-pseudomanifold, that is, a normal $d$-pseudomanifold $\Delta$ for which there exists a vertex $v\in\Delta$ satisfying $g_2(\Delta)=g_2(lk(v,\Delta))$. Using these concepts, they further characterized normal $3$-pseudomanifolds with relatively minimal $g_2$ when $\Delta$ has at most two singular vertices. 

\begin{proposition}[{\cite{BasakSwartz}}, Theorem $7.1$]\label{result on g_2=3 in dim 3}
Let $\Delta$ be a normal $3$-pseudomanifold which is not a triangulation of $\mathbb{S}^{3}$. If $g_2(\Delta)=3,$ then $\Delta$ is obtained by taking the one-vertex suspension of a triangulation of $\mathbb{RP}^{2}$ at a cone vertex and subdividing facets. 
\end{proposition}

Basak and Gupta further extended this classification by characterizing normal $3$-pseudomanifolds $\Delta$ with $g_2(\Delta)\leq 5$ in \cite{BasakGupta}. Moreover, Basak, Gupta, and Sarkar obtained combinatorial characterizations of normal $3$-pseudomanifolds with relatively small $g_2$, considering the cases of three singular vertices, including one $\mathbb{RP}^2$-singularity, and four singular vertices, including two $\mathbb{RP}^2$-singularities in \cite{BGS24}. Futher, they characterized normal $3$-pseudomanifolds $\Delta$ satisfying $g_2(\Delta) \leq g_2(lk(v,\Delta)) + 9$ for some vertex $v$, focusing on the cases where $\Delta$ has either one singularity or two singularities, at least one of which is an $\mathbb{RP}^2$-singularity in \cite{BGS23}.

The study of normal $d$-pseudomanifolds with respect to the $g_2$-invariant remains relatively limited in dimensions $d \geq 4$.  Specifically, a normal $d$-pseudomanifold $\Delta$ is said to be relatively $g_2$- and $g_3$-optimal if there exists a singular vertex $t$ such that $g_2(\Delta) = g_2(lk(t,\Delta))$ and $g_3(\Delta) = g_3(lk(t,\Delta)).$ Under these optimality conditions, they classified normal $4$-pseudomanifolds with at most two singular vertices. In a related direction, Basak and Sarkar classified homology $4$-manifolds $\Delta$ satisfying $g_2(\Delta) \leq 5$ \cite{BS24}. In particular, they obtained the following characterization of prime homology $4$-manifolds with $g_2=3$.

\begin{proposition}[{\cite{BS24}, Theorem 3.3}]\label{homology g_2=3}
Let $\Delta$ be a prime homology $4$-manifold with $g_2(\Delta)=3$. Then $\Delta$ can be obtained from a triangulated $4$-sphere with $g_2 \leq 2$ by either an edge expansion or a bistellar $1$-move followed by an edge contraction.
\end{proposition}

Motivated by these developments, in this paper, we classify normal $4$-pseudomanifolds $\Delta$ with $g_2(\Delta)=3$. In \cite{Zheng}, Zheng observed that, for every $d \ge 3$, there exist triangulations of $\mathbb{S}^{d-3} \star \mathbb{RP}^2$ with $g_2 = 3$, and asked whether this is the only non-spherical topological type possible when $g_2 = 3$. Basak and Swartz answered this question affirmatively for $d = 3$. In this paper, we extend their result to $d = 4$, providing a complete combinatorial characterization of all such triangulations. Normal $4$-pseudomanifolds with no singular vertices have already been classified by Basak and Sarkar in \cite{BS24}. Therefore, a central part of our investigation concerns the structure and number of singular vertices in such complexes. We show that if $\Delta$ contains singular vertices, then it has either three or four singular vertices. To establish our main results, we use the notion of \emph{triangle folding}, a combinatorial operation analogous to vertex folding along with the concept of the \emph{double-fold suspension} of a triangulation. These operations, together with various combinatorial tools from combinatorial topology, allow us to analyze the possible structures of $\Delta$ and distinguish the cases arising from different numbers of singular vertices. Combining these structural results with the properties of the $g_2$-invariant, we obtain a classification of normal $4$-pseudomanifolds satisfying $g_2(\Delta)=3$. Below, our main result characterizes a normal $4$-pseudomanifold with $g_2 = 3$:

\begin{maintheorem}
    Let $\Delta$ be a normal $4$-pseudomanifold with $g_2(\Delta)=3$. Then:
    \begin{itemize}
        \item if $\Delta$ contains no singular vertices, then $\Delta$ is a triangulated $4$-sphere that is a connected sum of prime triangulated $4$-spheres, where each prime triangulated $4$-sphere can be obtained from a triangulated $4$-sphere with $g_2 \leq 2$ by either an edge expansion or a bistellar $1$-move followed by an edge contraction;
        \item if $\Delta$ contains singular vertices, then $\Delta$ is obtained from a double-fold suspension of a triangulation of $\mathbb{RP}^{2}$ or its facet subdivisions, where each suspension is taken at a cone vertex.
    \end{itemize}
\end{maintheorem}

The remainder of the paper is organized as follows. In Section~\ref{preliminaries}, we recall basic definitions and results concerning simplicial complexes. In Section~\ref{Combinatorial Tools}, we collect several retriangulation operations on normal $d$-pseudomanifolds, which serve as the main combinatorial tools in our subsequent analysis. In Section~\ref{Characterization}, we apply these operations to obtain a combinatorial characterization of normal $4$-pseudomanifolds with $g_2=3$. We conclude in Section~\ref{Future Directions} with related open problems.

\section{Preliminaries}\label{preliminaries}
We begin by recalling some basic definitions. Throughout, all simplices are assumed to be geometric, all simplicial complexes are finite, and $\emptyset$ is the unique simplex of dimension $-1$ in every simplicial complex. The basic building block in this article is a simplex. An $n$-simplex $\sigma$ in $\mathbb{R}^m$, where $m\geq n$, is the convex hull of $(n+1)$ affinely independent points $v_0,v_1,\ldots,v_n$, denoted by $v_0v_1\ldots v_n$. These points are called the vertices of $\sigma$, and their set is denoted by $V(\sigma)$. The convex hull of any subset of $V(\sigma)$ is called a face $\tau$ of $\sigma$ and is denoted by $\tau \leq \sigma$. For an $n$-simplex $\sigma$, the union of all the proper faces of $\sigma$ is called the boundary of $\sigma$, denoted by $\partial(\sigma)$.

A \emph{simplicial complex} $\Delta$ is a finite collection of simplices in $\mathbb{R}^{m}$ for some $m\in \mathbb{N}$ such that $(i)$ whenever a simplex is in the simplicial complex $\Delta$, all of its faces belong to the simplicial complex $\Delta$, and $(ii)$ for any two simplices in $\Delta$, either their intersection is empty or it is a common face of both simplices. For a simplicial complex $\Delta$, its geometric carrier, denoted by $|\Delta|$, is the union of all its simplices, endowed with the subspace topology inherited from $\mathbb{R}^m$ for some $m \in \mathbb{N}$. The \emph{dimension} of the simplicial complex is the maximum dimension of a simplex in $\Delta$. Therefore, every simplex in the simplicial complex $\Delta$ is a \emph{face} of the simplicial complex and the maximal faces are called \emph{facets}. A simplicial complex $\Delta$ is called \emph{pure} if all of its maximal simplices are of the same dimension. And a simplicial complex $\Delta$ is called \emph{prime} if it does not contain any missing facets. A simplex $\sigma$ is called a \emph{missing simplex} of $\Delta$ if $\partial(\sigma) \subseteq \Delta$ but $\sigma \notin \Delta$. Given a subset $W\subseteq V(\Delta)$, the induced subcomplex of $\Delta$ on $W$, denoted by $\Delta[W]$, is defined as $\Delta[W]:=\{\sigma\in\Delta:V(\sigma)\subseteq W\}.$ For $0\leq k\leq n$, the $k$-skeleton of $\Delta$, denoted by $Skel_k(\Delta)$, is the subcomplex formed by all faces of $\Delta$ of dimension at most $k$. Moreover, if $\tau$ is a face of $\sigma$, then the simplex whose vertex set is $V(\sigma)\setminus V(\tau)$ is denoted by $\sigma-\tau$.

Two simplices $\sigma_1=u_0u_1\cdots u_p$ and $\sigma_2=v_0v_1\cdots v_q$ of dimensions $p$ and $q$, respectively, in $\mathbb{R}^m$, for some $m\in\mathbb{N}$, are said to be \emph{independent} if their vertices together are affinely independent. In this case, the simplex $u_0\cdots u_pv_0\cdots v_q$ of dimension $(p+q+1)$ is called the \emph{join} of $\sigma_1$ and $\sigma_2$, denoted by $\sigma_1\star\sigma_2$. Two simplicial complexes $\Delta_1$ and $\Delta_2$ are said to be \emph{independent} if $\sigma_1\star\sigma_2$ is a $(d_1+d_2+1)$-simplex for every pair of simplices $\sigma_1\in\Delta_1$ and $\sigma_2\in\Delta_2$ of dimensions $d_1$ and $d_2$, respectively. Their join is defined by $\Delta_1\star\Delta_2:=\{\sigma_1\star\sigma_2:\sigma_1\in\Delta_1,\ \sigma_2\in\Delta_2\}.$ The \emph{link} of a face $\sigma$ in $\Delta$ is defined by $lk(\sigma,\Delta):=\{\gamma\in\Delta:V(\gamma)\cap V(\sigma)=\emptyset,\ \gamma\star\sigma\in\Delta\}.$ The \emph{star} of $\sigma$ in $\Delta$ is given by $st(\sigma,\Delta):=\{\alpha\in\Delta:\alpha\leq \sigma \star \beta \text{ for some }\beta\in lk(\sigma,\Delta)\}.$

Let $\Delta$ be a pure $d$-dimensional simplicial complex such that every $(d-1)$-dimensional face is contained in at most two facets. A $(d-1)$-dimensional face $\tau\in \Delta$ is called a \emph{boundary face} if it is contained in exactly one facet of $\Delta$. The \emph{boundary} of $\Delta$, denoted by $\partial \Delta$, is the subcomplex generated by all boundary faces of $\Delta$. A simplicial $(d+1)$-dimensional polytope $P$ is called a stacked $(d+1)$-polytope if it can be obtained from a $(d+1)$-simplex by a finite sequence of stacking operations. Moreover, the boundary complex $\partial (P)$ of a stacked $(d+1)$-polytope is called a stacked $d$-sphere. Equivalently, a stacked $d$-sphere can be expressed as an iterated connected sum of boundaries of $(d+1)$-simplices.

\begin{definition}[Homology $d$-manifold]
Let $k$ be a field. A connected pure $d$-dimensional simplicial complex $\Delta$ is called a  $d$-dimensional $k$-homology sphere if, for every face $\sigma$ (possibly, empty face) of $\Delta$, and every $i\geq 0$, the reduced homology group $\widetilde{H}_i(lk(\sigma, \Delta);k) \cong \widetilde{H}_i(\mathbb{S}^{d-|\sigma|};k)$. Similarly, a connected pure $d$-dimensional simplicial complex  $\Delta$ is said to be a $d$-dimensional $k$-homology manifold without boundary if the link of every vertex is a $(d-1)$-dimensional $k$-homology sphere. 
\end{definition}

\begin{definition}[Normal $d$-pseudomanifold]
A connected pure $d$-dimensional simplicial complex $\Delta$ is called a \emph{normal $d$-pseudomanifold (possibly with boundary)} if every $(d-1)$-dimensional face of $\Delta$ is contained in at most two facets and the link $lk(\sigma, \Delta)$ is connected for every face $\sigma\in\Delta$ with $\dim(\sigma)\leq d-2$. If every $(d-1)$-dimensional face is contained in exactly two facets, then $\Delta$ is simply called a \emph{normal $d$-pseudomanifold}. For a normal $d$-pseudomanifold with boundary, the \emph{boundary} of $\Delta$, denoted by $\partial\Delta$, is the subcomplex generated by all $(d-1)$-dimensional faces that are contained in exactly one facet.
\end{definition}

In particular, for a fixed dimension $d$, we have the following hierarchy of the classes:
\[
\text{the class of homology }d\text{-manifolds} \subseteq \text{the class of normal }d\text{-pseudomanifolds}.
\]

For a $d$-dimensional simplicial complex, one of the most important combinatorial tools is the $f_i$-numbers, where $f_i$ is the number of $i$-dimensional faces in $\Delta$. The vector $(f_{-1},f_0,f_1,\dots,f_d)$ is called the \emph{$f$-vector} of $\Delta.$ In particular, $f_0$ and $f_1$ denote the numbers of vertices and edges of $\Delta$, respectively. With the help of this $f$-vector, we will define the \emph{$h$-vector} $h(\Delta)= (h_0,h_1,\dots,h_{d+1})$ by the relation 
$$ h_i(\Delta)=\sum_{j=0}^{i}(-1)^{i-j} \binom{d+1-j}{i-j}f_{j-1}(\Delta).$$
Also, we define the \emph{$g$-vector} by the relation $g_i(\Delta):= h_i(\Delta)-h_{i-1}(\Delta)$. Moreover, the $g$-vector can be written in terms of the $f$-vector via
\[
g_i(\Delta)=\sum_{j=0}^{i}(-1)^{i-j}\binom{d+2-j}{i-j}f_{j-1}(\Delta).
\]

\noindent From now onward, we will use $\Delta$ for a normal $4$-pseudomanifold and $K$ for a normal $d$-pseudomanifold. In particular, for a  normal $d$-pseudomanifold $K$, $g_2(K)=f_1(K)-(d+1)f_0(K) + \binom{d+2}{2}.$

\begin{lemma}\label{prop:link}
Let $K$ be a connected $d$-dimensional simplicial complex, for $d\geq 2$. Then $K$ is a \emph{normal $d$-dimensional pseudomanifold} if and only if for every vertex $v \in K$, the link $lk(v, K)$ is a connected normal $(d-1)$-pseudomanifold.
    
\end{lemma}

\begin{proof}
Since $K$ is pure of dimension $d$, every face of $K$ is contained in a $d$-dimensional facet. In particular, for any $\tau \in lk(v, K)$, the face $\tau \star v$ is contained in a facet $\sigma \star v$ of $K$, where $\dim(\sigma)=d-1$. Thus, $\sigma \in lk(v, K)$ contains $\tau$, showing that $lk(v, K)$ is pure of dimension $d-1$.

Let $\tau$ be a $(d-2)$-dimensional face of $lk(v, K)$. Then $\tau \star v$ is a $(d-1)$-dimensional face of $K$. Since $K$ is a normal pseudomanifold, $\tau \star v$ is contained in exactly two $d$-dimensional facets, say $\sigma_1 \star v$ and $\sigma_2 \star v$, of $K$. Therefore, $\tau$ is contained in exactly two facets, namely $\sigma_1$ and $\sigma_2$, of $lk(v, K)$. Hence, each $(d-2)$-dimensional face of $lk(v, K)$ is contained in exactly two $(d-1)$-dimensional faces.

Let $\tau \in lk(v, K)$ be any face of dimension at most $d-3$. By the definition of the link, we have $lk(\tau, lk(v, K)) = lk(\tau \star v, K)$. Since $K$ is a normal $d$-pseudomanifold, the link $lk(\tau \star v, K)$ is connected. Hence, the link of every face of dimension at most $d-3$ in $lk(v, K)$ is connected. Therefore, $lk(v, K)$ is a normal $(d-1)$-pseudomanifold.

Conversely, assume that $K$ is a connected simplicial complex such that, for every vertex $v \in K$, $lk(v, K)$ is a normal $(d-1)$-dimensional pseudomanifold.

First, we show that $K$ is pure of dimension $d$. Let $\sigma$ be a maximal face of $K$. Since $K$ is connected, $\sigma = v \star \tau$ for some vertex $v$ and face $\tau$ in $K$. Then $\tau \in lk(v, K)$. Since $lk(v, K)$ is pure of dimension $d-1$, $\tau$ is contained in a $(d-1)$-simplex $\tau_1$ of $lk(v, K)$. Consequently, $\sigma = v \star \tau$ is contained in $v \star \tau_1$, which is a $d$-dimensional face of $K$. Since $\sigma$ is maximal, we must have $\sigma = v \star \tau_1$ and hence $\dim(\sigma)=d$. Thus, $K$ is pure of dimension $d$.

 Let $\sigma=\tau\star v$ be a $(d-1)$-dimensional face of  $K$. Then $\tau$ is a $(d-2)$-dimensional face of $lk(v, K)$. Since $lk(v, K)$ is a normal $(d-1)$-dimensional pseudomanifold, $\tau$ is contained in exactly two facets of $lk(v, K)$, say $\sigma_1$ and $\sigma_2$. Consequently, $\sigma_1 \star v$ and $\sigma_2 \star v$ are $d$-dimensional facets of $K$ containing $\tau \star v$. Moreover, these are the only such facets, since every facet of $K$ containing $\tau \star v$ corresponds to a facet of $lk(v, K)$ containing $\tau$. Hence, every $(d-1)$-dimensional face of $K$ is contained in exactly two $d$-dimensional facets.

Let $\sigma \in K$ be a face with $\dim(\sigma)\leq d-2$. If $\sigma$ is a vertex, then $lk(\sigma, K)$ is connected by the given condition. Otherwise, write $\sigma=\tau\star v$ for some vertex $v$ and face $\tau$ with $\dim(\tau)\leq d-3$. Then $\tau\in lk(v, K)$. Since $lk(v, K)$ is a normal pseudomanifold, $lk(\tau, lk(v, K))$ is connected. By the definition of the link, we have $lk(\tau, lk(v, K))=lk(\sigma, K).$ Hence, $lk(\sigma, K)$ is connected. Therefore, $K$ is a normal $d$-dimensional pseudomanifold.
\end{proof}

\begin{definition}
Let $K$ be a normal $d$-pseudomanifold, and let $v$ be a vertex of $K$. If $lk(v,K)$ is a triangulation of the $(d-1)$-sphere, then $v$ is called a \emph{nonsingular vertex} of $K$. Otherwise, if $lk(v,K)$ is a normal $(d-1)$-pseudomanifold that is not a triangulation of the $(d-1)$-sphere, then $v$ is called a \emph{singular vertex} of $K$.
\end{definition}

The following most fundamental results concerning a relation between the $g_i$'s was originally established by McMullen [\cite{McMullen70}, p.$183$] for simplicial polytopes and was subsequently extended by Swartz [\cite{Swartz05}, Proposition $2.3$] to all pure simplicial complexes, which is now commonly referred to as McMullen's integral formula.

\begin{proposition}\label{link with g_2 and g_3}
If $K$ is a pure $d$-dimensional simplicial complex, then for $0\leq i\leq \left\lfloor \frac{d}{2}\right\rfloor$, 
\[
\sum_{v\in V(K)} g_i(lk(v,K)) = (i+1)g_{i+1}(K)+(d+2-i)g_i(K).
\]
\end{proposition}

\begin{proposition}[\cite{Fogelsanger,Kalai}]\label{g2 of link is bounded by g2 of complex}
Let $d\geq 3$, and let $K$ be a normal $d$-pseudomanifold. Then $g_2(lk(\sigma,K))\leq g_2(K)$, for every face $\sigma$ of co-dimension $3$ or more in $K$.
\end{proposition}

\section[Combinatorial Retriangulations of Normal d-Pseudomanifolds]{Combinatorial Retriangulations of Normal $d$-Pseudomanifolds}\label{Combinatorial Tools}

\subsection{Combinatorial Operations and Constructions}
In this subsection, we collect all the combinatorial tools that are used in this article to characterize normal $4$-pseudomanifolds with $g_2 = 3$. We also employ the concept of triangle folding and its effect on the $g_2$ number in a similar manner to vertex folding and edge folding.

\begin{definition}[Handle addition and Connected sum \cite{Walkup}] 
Suppose $\sigma_1$ and $\sigma_2$ are two facets of a $d$-dimensional simplicial complex $K$. A bijection $\psi:\sigma_1\to\sigma_2$ is called \emph{admissible} if the distance between $x$ and $\psi(x)$ in the $1$-skeleton of $K$ is at least three for every $x\in\sigma_1$. Given an admissible bijection $\psi$, the simplicial complex $K^\psi$ is obtained by identifying each face $\rho\subseteq\sigma_1$ with $\psi(\rho)\subseteq\sigma_2$, and then removing the facet resulting from the identification of $\sigma_1$ and $\sigma_2$. If $\sigma_1$ and $\sigma_2$ belong to the same connected component of $K$, the operation is called a \emph{handle addition}. Otherwise, if they belong to distinct connected components, the operation is called a \emph{connected sum}, denoted by $K_1\#_\psi K_2$, where $K_1$ and $K_2$ are disjoint subcomplexes of $K$ containing $\sigma_1$ and $\sigma_2$, respectively. Let $\sigma$ denote the $d$-simplex obtained by identifying $\sigma_1$ and $\sigma_2$. Then $\sigma$ is a missing simplex of $K$. In the case of a connected sum $K=K_1\#_\psi K_2$, we say that $\partial(\sigma)$ \emph{separates} $K$ into the two summands $K_1$ and $K_2$. We also denote this decomposition by $K=K_1\#_{\partial(\sigma)}K_2$. Note that, in this case, the induced subcomplex $K[V(K)\setminus V(\sigma)]$ is disconnected. On the other hand, if $K[V(K)\setminus V(\sigma)]$ is connected, we say that $\partial(\sigma)$ \emph{does not separate} $K$. In this case, $K$ cannot be expressed as $K_1\#_{\partial(\sigma)}K_2$ for any complexes $K_1$ and $K_2$.
\end{definition}

The effect of handle addition and connected sum on the $g$-numbers of a $d$-dimensional simplicial complex $K$ follows from a direct computation. In particular, under an admissible handle addition, we have
\begin{equation}\label{g_i: handles}
g_i(K^\psi)=g_i(K)+(-1)^i\binom{d+2}{i},
\qquad i=2,3.
\end{equation}
On the other hand, the $g$-numbers are additive under connected sum, that is,
\begin{equation}\label{g_2:connected sum}
g_i(K_1\#_\psi K_2)
=g_i(K_1)+g_i(K_2),
\qquad i=2,3.
\end{equation}

\begin{definition}[$k$-simplex folding]
Let $\sigma_1$ and $\sigma_2$ be two facets of a simplicial complex $K$ such that $\sigma_1\cap\sigma_2=\sigma,$ where $\sigma=v_1v_2\cdots v_{k+1}$ is a $k$-simplex. A bijection $\psi:\sigma_1\rightarrow\sigma_2$ is called a \emph{$k$-simplex folding admissible map} if it fixes every vertex of the common face, that is, $\psi(v_i)=v_i,1\le i\le k+1,$ and, for each vertex $x\in V(\sigma_1)\setminus V(\sigma)$, every path of length two connecting $x$ and $\psi(x)$ is of the form $P(x,v_i,\psi(x))$ for some $v_i\in V(\sigma)$. Given such a map $\psi$, we obtain a simplicial complex $K^\psi_{\sigma}$ by identifying each pair of faces $\rho_1\le \sigma_1$ and $\rho_2\le \sigma_2$ for which $\psi(\rho_1)=\rho_2,$ and then removing the facet resulting from the identification of $\sigma_1$ and $\sigma_2$. The simplicial complex $K^\psi_{\sigma}$ obtained in this way is called the \emph{$k$-simplex folding} of $K$ along the simplex $\sigma$. Conversely, the original complex $K$ is referred to as a \emph{$k$-simplex unfolding} of $K^\psi_{\sigma}$.
\end{definition}

The parameter $k$ determines the type of folding operation obtained. When $k=0$, the common face consists of a single vertex, and the construction specializes to the \emph{vertex folding}, as introduced in \cite{BasakSwartz}. Similarly, when $k=1$, the common face is an edge, and the resulting operation is exactly the \emph{edge folding} introduced in \cite{BasakSwartz}. In addition, a direct calculation shows that if $K^\psi_\sigma$ is obtained from a $d$-dimensional simplicial complex $K$ by performing a \emph{$k$-simplex folding} at the $k$-simplex $\sigma$, then
\begin{equation}\label{k-simplex folding g2}
g_i(K^\psi_\sigma)
=
g_i(K)+(-1)^i\binom{d+1-k}{i},
\qquad \text{for } i=2,3.
\end{equation}

\begin{definition}[Cone vertex]
A vertex $v$ of a simplicial complex $K$ is called a \emph{cone vertex} if it is adjacent to every other vertex of $K$.
\end{definition}

\begin{definition}[One-vertex suspension \cite{BagchiDatta98}]\label{one-vertex  suspension}
Let $K$ be a normal $(d-1)$-pseudomanifold and $v$ be a vertex in $K$. Consider the  normal $d$-pseudomanifold $\sum_{v,u}K:=(v\star\{\tau\in K : v\nleq\tau\})\cup(u\star K)$, where $u$ is a new vertex. The complex $\sum_{v,u}K$ is called an \textit{one-vertex suspension} of $K$ with respect to the vertex $v$.
\end{definition}

Equivalently, let $K$ be a triangulation, and let $v$ be a vertex of $K$. Then $lk(uv,\Sigma_{v,u}K)=lk(v,K),$ where $\Sigma_{v,u}K$ denotes the one-vertex suspension of $K$ with respect to $v$. From the above definition, it is easy to see that the facets of $\Sigma_{v,u}K$ are precisely of the following two types: $\{v\star\sigma,\;u\star\sigma: \sigma\text{ is a facet of }K\text{ not containing } v\}$ and $\{uv\star\tau: \tau\text{ is a facet of }lk(v,K)\}.$ In particular,  every facet of $\Sigma_{v,u}K$ contains either the vertex $v$, the vertex $u$, or the edge $uv$.


\begin{definition}[Double-fold Suspension]\label{Double-fold suspension}
Let $K$ be a normal $(d-2)$-pseudomanifold, and let $K_1 = \Sigma_{v,u} K$ be obtained by a one-vertex suspension of $K$ with respect to a vertex $v \in K$, where $u$ is the new vertex. Now, let $$K_2=\displaystyle\sum_{x,y}\left(\textstyle\sum_{v,u}K\right)$$ be obtained by a one-vertex suspension of $K_1$ with respect to a vertex $x \in K_1$, where $y$ is the new vertex. Then the normal $d$-pseudomanifold $K_2$ is called a double-fold suspension of $K$.
\end{definition}

\begin{Observation}
By Definition \ref{Double-fold suspension}, let $K$ be a triangulated non-spherical surface, and let $K_1=\sum_{v,u}K$ be obtained from $K$ by a one-vertex suspension, where $v$ is the cone vertex of $K$ (if it exists) and $u$ is the new vertex. Thus, $u$ and $v$ are the singular vertices of $K_1$. Now, let $K_2=\sum_{x,y}K_1$ be obtained by another one-vertex suspension, where $x$ is the cone vertex of $K_1$ and $y$ is the new vertex. Then $g_2(K_2)=g_2(K_1)=g_2(K)$, and depending on the choice of $x$, we have the following two possibilities to obtain $K_2$ from $K_1$: \begin{enumerate}[label=(\roman*)]
\item If $x\in\{u,v\}$, then the number of singular vertices of $K_2$ is exactly three.

\item If $x\notin\{u,v\}$ and such cone vertex $x$ in $K_1$ exists, then the number of singular vertices of $K_2$ is exactly four.
\end{enumerate}
\end{Observation}

\begin{definition}[Central Retriangulation \cite{Zheng}]
Let $K$ be a $d$-dimensional simplicial complex and let $B$ be a subcomplex of $K$ that is a simplicial $d$-ball. The \emph{central retriangulation} of $K$ along $B$, denoted by $\operatorname{crtr}_B(K)$, is the new complex obtained by removing all the interior faces of $B$ and replacing them with the interior faces of the cone over the boundary of $B$, where the cone point is a new vertex $u$.
\end{definition}

\begin{definition}[Bisteller $i$-move]
Let $K$ be a normal $d$-pseudomanifold, and let $\sigma$ be a $(d-i)$-simplex in $K$, where $1\leq i\leq (d-1)$. If $lk(\sigma, K)=\partial(\tau)$, where $\tau$ is an $i$-simplex and $\tau\notin K$, then consider the normal $d$-pseudomanifold $K' := \bigl(K\setminus(\sigma\star\partial(\tau))\bigr)\cup \bigl(\tau\star\partial(\sigma)\bigr).$ We say that the complex $K'$ is obtained from $K$ by a \emph{bistellar $i$-move} with respect to the pair $(\sigma,\tau)$. 
\end{definition}

\begin{definition}[Edge Expansion and Edge Contraction]
Let $K$ be a normal $d$-pseudomanifold, and let $w$ be a vertex of $K$. Suppose that $S$ is a normal $(d-2)$-pseudomanifold contained in $lk(w,K)$, and that there exist two normal $(d-1)$-pseudomanifolds, $D_1$ and $D_2$, with common boundary complex $S$, such that $lk(w,K)=D_1\cup D_2$. Let $u$ and $v$ be two new vertices, and let $uv$ be a new edge. The complex
$K' := (K\setminus st(w,K))\cup (uv\star S)\cup (u\star D_1)\cup (v\star D_2)$
is said to be obtained from $K$ by an \emph{edge expansion} with respect to the vertex $w$ and the normal $(d-2)$-pseudomanifold $S$. The reverse operation is called an \emph{edge contraction}. More precisely, let $K'$ be a normal $d$-pseudomanifold containing an edge $uv$ such that $lk(u,K')\cap lk(v,K')=lk(uv,K')$. Let $w$ be a new vertex, and define
$K := \left(K'\setminus\{\sigma,\tau\mid u\in V(\sigma),\ v\in V(\tau)\}\right)\cup \{w\star(\sigma-u),w\star(\tau-v)\mid u\in V(\sigma),\ v\in V(\tau)\}.$
Then $K$ is said to be obtained from $K'$ by contracting the edge $uv$ to the vertex $w$. Thus, edge expansion and edge contraction are reverse operations.
\end{definition}

\begin{definition}
Let $K$ be a normal $d$-pseudomanifold, where $d\geq 3$. For an edge $uv\in K$, we say that $uv$ satisfies the \emph{link condition} if $lk(u,K)\cap lk(v,K)=lk(uv,K)$.
\end{definition}

\subsection{Structural Results from Combinatorial Operations}
In this subsection, we describe how combinatorial operations are used as combinatorial tools for characterizing normal $4$-pseudomanifolds with $g_2=3$. We begin with the following lemma, which describes the contraction of an edge in a normal pseudomanifold.

\begin{lemma}\label{edge expansion and edge contraction}
An edge expansion or an edge contraction of a normal $d$-pseudomanifold results in a normal $d$-pseudomanifold.
\end{lemma}

\begin{proof}
We prove the statement by induction on the dimension $d$. For the base case, let $d=2$. Let $K$ be a normal $2$-pseudomanifold, that is, a closed connected surface, and let $w$ be a vertex of $K$. Let $lk(w,K)=C(v_1,v_2,\ldots,v_n,v_1)$. Suppose that $S=\{v_1,v_i\}$ is a normal $0$-pseudomanifold contained in $lk(w,K)$. The complex $K'$ is obtained from $K$ by replacing the $2$-ball $w\star C_n(v_1,v_2,\ldots,v_n,v_1)$ with the $2$-ball $(uv\star \{v_1,v_i\})\cup (u\star P(v_1,v_2,\ldots,v_i))\cup (v\star P(v_i,v_{i+1},\ldots,v_n,v_1)$. Hence, $K'$ is also a normal $2$-pseudomanifold. Conversely, suppose that $K'$ is a normal $2$-pseudomanifold, and let $uv$ be an edge of $K'$ satisfying $lk(u,K')\cap lk(v,K')=lk(uv,K')$. Let $lk(uv,K')=\{v_1,v_i\}$, $lk(u,K')=C(v_1,v_2,\ldots,v_i,v,v_1)$, and $lk(v,K')=C(v_i,v_{i+1},\ldots,v_n,v_1,u,v_i)$. Then $K$ is obtained from $K'$ by replacing the $2$-ball $(uv\star \{v_1,v_i\})\cup (u\star P(v_1,v_2,\ldots,v_i))\cup (v\star P(v_i,v_{i+1},\ldots,v_n,v_1))$ with the $2$-ball $w\star C_n(v_1,v_2,\ldots,v_n,v_1)$. Thus, $K$ is also a normal $2$-pseudomanifold. Therefore, the statement holds for $d=2$.

We assume that the statement holds for dimension $d-1$, where $d\geq 3$. Let $K$ be a normal $d$-pseudomanifold, and let $w$ be a vertex of $K$. Suppose that $S$ is a normal $(d-2)$-pseudomanifold contained in $lk(w,K)$, and that there exist two normal $(d-1)$-pseudomanifolds, $D_1$ and $D_2$, with common boundary complex $S$, such that $lk(w,K)=D_1\cup D_2$. Let $u$ and $v$ be two new vertices, and let $uv$ be a new edge. Define $K':=(K\setminus st(w,K))\cup (uv\star S)\cup (u\star D_1)\cup (v\star D_2)$. If $x$ is a vertex of $K$ outside $st(w,K)$, then $lk(x,K')=lk(x,K)$. If $x$ is a vertex of $st(w,K)\setminus S$, then $lk(x,K')$ is obtained from $lk(x,K)$ by replacing the vertex $w$ with either $u$ or $v$. If $x$ is a vertex of $S$, then $lk(x,K')$ is obtained from $lk(x,K)$ by an edge expansion with respect to the vertex $w$ and the normal $(d-3)$-pseudomanifold $lk(x,S)$. Further, $lk(u,K')=D_1\cup (v\star S)$ and $lk(v,K')=D_2\cup (u\star S)$. Thus, by the induction hypothesis and Lemma~\ref{prop:link}, $K'$ is a normal $d$-pseudomanifold.

Conversely, let $K'$ be a normal $d$-pseudomanifold, and let $uv$ be an edge of $K'$ satisfying $lk(u,K')\cap lk(v,K')=lk(uv,K')$. Let $K$ be obtained from $K'$ by contracting the edge $uv$ to a vertex $w$. If $x$ is a vertex of $K'$ outside $st(u,K')\cup st(v,K')$, then $lk(x,K)=lk(x,K')$. If $x$ is a vertex of $(st(u,K')\cup st(v,K'))\setminus st(uv,K')$, then $lk(x,K)$ is obtained from $lk(x,K')$ by replacing either the vertex $u$ or the vertex $v$ with $w$. If $x$ is a vertex of $st(uv,K')$, then $lk(x,K)$ is obtained from $lk(x,K')$ by contracting the edge $uv$ to the vertex $w$. Further, $lk(w,K)=(lk(u,K')\setminus st(uv,K'))\cup (lk(v,K')\setminus st(uv,K'))\cup lk(uv,K')$. Thus, by the induction hypothesis and Lemma~\ref{prop:link}, $K$ is a normal $d$-pseudomanifold. This completes the proof.
\end{proof}

Observe that, if $S$ has $n$ vertices, then $f_0(K')=f_0(K)+1$ and $f_1(K')=f_1(K)+n+1$. Therefore, $g_2(K')=g_2(K)+n-d$.

\begin{proposition}[\cite{BagchiDatta98}]\label{max singularities d+4}
The geometric realization of a normal $d$-pseudomanifold with $d+4$ vertices is either a sphere or an iterated suspension of the real projective plane. Consequently, for $d\geq 2$, a normal $d$-pseudomanifold with $d+4$ vertices has at most $2(d-2)$ singular vertices.
\end{proposition}

\begin{lemma}\label{addition of a missing simplex}
Let $K$ be a normal $d$-pseudomanifold, and let $w$ be a vertex of $K$ such that $lk(w,K)=K_1\#_{\tau}K_2$, where $\tau\notin K$, and $K_1$ and $K_2$ are some normal $(d-1)$-pseudomanifolds. Then the complex $\bar K:=(K\setminus st(w,K))\cup (u\star K_1)\cup (v\star K_2)$ is a normal $d$-pseudomanifold satisfying $g_2(K')=g_2(K)-1$. 
\end{lemma}

\begin{proof}
Let $K'$ be the normal $d$-pseudomanifold obtained from $K$ by an edge expansion with respect to the vertex $w$ and the normal $(d-2)$-pseudomanifold $\partial(\tau)$, as described in Lemma~\ref{edge expansion and edge contraction}. Since $\partial(\tau)$ has $d$ vertices, we have $g_2(K')=g_2(K)$. Moreover, since $\tau\notin K$, we have $\tau\notin K'$. Further, $lk(uv,K')=\partial(\tau)$. Let $\bar K$ be the normal $d$-pseudomanifold obtained from $K'$ by a bistellar $(d-2)$-move, replacing $uv\star\partial(\tau)$ with $\partial(uv)\star\tau$. Then $\bar K=(K\setminus st(w,K))\cup(u\star K_1)\cup(v\star K_2)$ is a normal $d$-pseudomanifold satisfying $g_2(\bar K)=g_2(K)-1$.
\end{proof}

\begin{proposition}[{\cite{BasakSwartz}, Lemma $5.8$}]\label{vertex outside star}
Let $K$ be a normal $d$-pseudomanifold such that $g_2(K)=g_2(lk (t,K))$. If a vertex $v$ is not in $st (t,K)$, then $lk (v,K)$ is a stacked sphere.
\end{proposition}

\begin{proposition}[Lemma 3.5, \cite{BasakSwartz}] \label{3-dim vertex folding}
Let $\Delta$ be a normal $3$-pseudomanifold and let $\sigma = v_1v_2v_3v_4$ be a missing facet of $\Delta$. Assume that, for each $x \in \{v_2, v_3, v_4\}$, the complex $\partial(\sigma-x)$ separates $lk(x,\Delta)$ into two summands. Further, assume that  the complex $\partial(\sigma-v_1)$ does not separate $lk(v_1\Delta)$. Then $\Delta$ is obtained from a normal $3$-pseudomanifold $\Delta'$ by a vertex folding along the vertex $v_1$.
\end{proposition}

\begin{proposition}[Lemma 3.6, \cite{BasakSwartz}] \label{3-dim edge folding}
Let $\Delta$ be a normal $3$-pseudomanifold and let $\sigma = v_1v_2v_3v_4$ be a missing facet of $\Delta$. Assume that, for each $x \in \{v_3, v_4\}$, the complex $\partial(\sigma-x)$ separates $lk(x,\Delta)$ into two summands. Further, assume that a small neighborhood of $|\partial(\sigma-v_1)|$ in $|lk(v_1,\Delta)|$ is a Möbius strip. Then $\Delta$ is obtained from a normal $3$-pseudomanifold $\Delta'$ by an edge folding along the edge $v_1v_2$.
\end{proposition}

\begin{lemma}\label{d-dim k-simplex folding}
Let $K$ be a normal $d$-pseudomanifold with $d \ge 3$, and let $\sigma = v_1v_2\cdots v_{d+1}$ be a missing facet of $K$. Let $v_1v_2\cdots v_{k+1}$ be a $k$-face of $\sigma$, where $0\leq k\leq d-2$. For $k=-1$, we take the empty face of $\sigma$. Assume that for each $x \in \{v_{k+2}, v_{k+3}, \dots, v_{d+1}\}$, the complex $\partial(\sigma - x)$ separates $lk(x, K)$ into two summands, where $-1\leq k\leq d-2$. Furthermore, assume that:
\begin{itemize}
    \item for $d \geq k+3$, $\partial(v_{k+2} v_{k+3} \cdots v_{d+1})$ does not separate $lk( v_1v_2\cdots v_{k+1}, K)$;
    \item for $d = k+2$, a small neighborhood of $|\partial(\sigma - v_{i_1}v_{i_2}\cdots v_{i_{k}}) |$ in $|lk(v_{i_1}v_{i_2}\cdots v_{i_{k}}, K)|$ is a M\"obius strip, for $i_1, i_2, \dots,i_{k} \in \{1, 2, \dots, k+1 \}$.
\end{itemize}
Then $K$ is obtained from a normal $d$-pseudomanifold by a $k$-simplex folding along the $k$-simplex $v_1v_2\cdots v_{k+1}$, where $0\leq k\leq d-2$. In the case $k=-1$, $K$ is obtained from a normal $d$-pseudomanifold by a handle addition.
\end{lemma}

\begin{proof}
Consider $-1\leq k\leq d-2$. Suppose that $lk(v_1\cdots\hat{v_m}\cdots v_{d+1},K)=\{p_m,n_m\}$, where $\hat{v_m}$ indicates the omission of the vertex $v_m$ from the simplex $\sigma$, for $1\leq m\leq d+1$. Since the complex $\partial(v_1v_2\cdots v_d)$ separates $lk(v_{d+1},K)$ into two summands, say $S_{d+1}^{+}$ and $S_{d+1}^{-}$, we have $lk(v_{d+1},K)=S_{d+1}^{+}\#_{\partial(v_1v_2\cdots v_d)}S_{d+1}^{-}$. For each $1\leq m\leq d$, the vertices $p_m$ and $n_m$ lie in different summands. Without loss of generality, assume that $p_m\in S_{d+1}^{+}$ and $n_m\in S_{d+1}^{-}$ for all $1\leq m\leq d$. Furthermore, the subcomplex $\partial(v_1v_2\cdots v_{d-1})$ separates $lk(v_dv_{d+1},K)$ into two summands, each of which lies entirely in either $S_{d+1}^{+}$ or $S_{d+1}^{-}$. The summand contained in $S_{d+1}^{+}$ (respectively, $S_{d+1}^{-}$) contains $p_m$ (respectively, $n_m$), for $1\leq m\leq d-1$. Similarly, since the subcomplex $\partial(v_1v_2\cdots v_{d-1}v_{d+1})$ separates $lk(v_d,K)$ into two summands, each containing one of the two summands of $lk(v_dv_{d+1},K)$, we denote by $S_d^{+}$ (respectively, $S_d^{-}$) the summand containing $p_m$ (respectively, $n_m$), for $1\leq m\leq d-1$. Without loss of generality, we may further assume that $p_{d+1}\in S_d^{+}$ and $n_{d+1}\in S_d^{-}$. For $k\leq i\leq d-3$, if, for each $x\in\{v_{i+2},v_{i+3},\dots,v_{d-1}\}$, the complex $\partial(\sigma-x)$ separates $lk(x,K)$ into two  summands, we denote by $S_x^{+}$ (respectively, $S_x^{-}$) the summand containing $p_{d+1}$ (respectively, $n_{d+1}$). Finally, for each $x\in\{v_{k+2},v_{k+3},\ldots,v_{d+1}\}$, we denote the sets $V(S_x^{+})\setminus V(\sigma)$ and $V(S_x^{-})\setminus V(\sigma)$ by $V_x^{+}$ and $V_x^{-}$, respectively.

We now claim that, for each $i\in\{k+2,k+3,\dots,d+1\}$, the subcomplex $S_{v_i}^{+}$ (respectively, $S_{v_i}^{-}$) contains $p_j$ (respectively, $n_j$) for every $j\in\{1,2,\dots,d+1\}\setminus\{i\}$. By the preceding argument, the claim holds for $i=d,d+1$. Now, let $i\in\{k+2,k+3,\dots,d-1\}$, if this set is nonempty. The subcomplex $\partial(v_1v_2\cdots\hat{v_i}\cdots v_{d-1}v_{d+1})$ separates $lk(v_iv_d,K)$ into two summands, each of which is entirely contained in either $S_d^{+}$ or $S_d^{-}$. Since $p_{d+1}\in S_d^{+}$ (respectively, $n_{d+1}\in S_d^{-}$), the summand contained in $S_d^{+}$ (respectively, $S_d^{-}$) contains $p_j$ (respectively, $n_j$) for every $j\in\{1,2,\dots,d+1\}\setminus\{i,d\}$. Moreover,  Since $p_{d+1}\in S_i^{+}$ (respectively, $n_{d+1}\in S_i^{-}$), this summand is also contained in $S_i^{+}$ (respectively, $S_i^{-}$), and hence we conclude that $S_i^{+}$ (respectively, $S_i^{-}$) contains $p_j$ (respectively, $n_j$) for every $j\in\{1,2,\dots,d+1\}\setminus\{i,d\}$. Applying the same argument with $v_{d+1}$ in place of $v_d$, we obtain that $S_i^{+}$ (respectively, $S_i^{-}$) contains $p_j$ (respectively, $n_j$) for every $j\in\{1,2,\dots,d+1\}\setminus\{i,d+1\}$. Combining these two inclusions, we conclude that $S_i^{+}$ (respectively, $S_i^{-}$) contains $p_j$ (respectively, $n_j$) for every $j\in\{1,2,\dots,d+1\}\setminus\{i\}$. This establishes the claim.

We now claim that, for $\tau \in K$, if $V(\tau)\cap V(\sigma)=\{u_1,u_2,\dots,u_l\}\cup T$, where $T\subseteq\{v_1,v_2,\dots,v_{k+1}\}$ (possibly $T=\emptyset$) and $u_1,u_2,\dots,u_l\in\{v_{k+2},v_{k+3},\dots,v_{d+1}\}$, then the vertices of $\tau$ not belonging to $\sigma$ lie entirely in either $V_x^+$ or $V_x^-$ for every $x\in\{u_1,u_2,\ldots,u_l\}$. If $l=1$, the claim is immediate. Now, let $l\geq 2$, and write $\tau=v_iv_j\star\beta$ for some $i,j\in\{k+2,k+3,\dots,d+1\}$. Suppose that $V(\beta)\setminus V(\sigma)\subseteq V_i^+$ (respectively, $V_i^-$). The complex $\partial(\sigma-v_iv_j)$ separates $lk(v_iv_j,K)$ into two summands, and the summand containing $\beta$ also contains $p_m^+$ (respectively, $n_m^-$) for every $m\in\{1,2,\dots,d+1\}\setminus\{i,j\}$. Since $\beta$ and $p_m^+$ (respectively, $n_m^-$) belong to the same summand of $lk(v_j,K)$ separated by $\sigma-v_j$, we obtain $\beta\in S_{v_j}^+$ (respectively, $\beta\in S_{v_j}^-)$. This completes the proof of the claim.

We now construct a new simplicial complex $K'$ with vertex set $V(K')=(V(K)\setminus \{v_{k+2},v_{k+3},\dots$, $v_{d+1}\}) \sqcup \{v_{k+2}^{+},v_{k+3}^{+},\dots,v_{d+1}^{+},v_{k+2}^{-},v_{k+3}^{-},\dots,v_{d+1}^{-}\}$. The facets of $K'$ are given by $\{\tau' : \tau$ is a  $d$-simplex in  $K\}$ $\cup \{v_1v_2\cdots v_{k+1}v_{k+2}^{+}v_{k+3}^{+}\cdots v_{d+1}^{+},v_1v_2\cdots v_{k+1}v_{k+2}^{-}v_{k+3}^{-}\cdots v_{d+1}^{-}\}$, where $\tau'$ is defined as follows:
\begin{enumerate}[label=$(\roman*)$]
\item If $V(\tau)\cap V(\sigma)=T$, where $T\subseteq \{v_1,v_2,\dots,v_{k+1}\}$ (possibly $T=\emptyset$), then we set $\tau'=\tau$.

\item If $V(\tau) \cap V(\sigma)=\{u_1,u_2,\dots,u_l\}\cup T$, where $T\subseteq\{v_1,v_2,\dots,v_{k+1}\}$ (possibly $T=\emptyset$), and $u_1,u_2,\dots$, $u_l \in \{v_{k+2},v_{k+3},\dots,v_{d+1}\}$, then the vertices of $\tau$ not belonging to $\sigma$ lie entirely in either $V_x^{+}$ or $V_x^{-}$ for every $x\in\{u_1,u_2,\ldots,u_l\}$, as described in the previous paragraph. We therefore define $\tau'$ by replacing the vertices $u_1,u_2,\ldots,u_l$ with $u_1^{+},u_2^{+},\ldots,u_l^{+}$ if $V(\tau)\setminus\{u_1,u_2,\ldots,u_l\}\subseteq V_x^{+}$ for every $x\in\{u_1,u_2,\ldots,u_l\}$, and with $u_1^{-},u_2^{-},\ldots,u_l^{-}$ if $V(\tau)\setminus\{u_1,u_2,\ldots,u_l\}\subseteq V_x^{-}$ for every $x\in\{u_1,u_2,\ldots,u_l\}$.
\end{enumerate}

Consider the bijection $\psi: K'\longrightarrow K'$ that maps $(v_1,v_2,\dots,v_{k+1},v_{k+2}^{+},v_{k+3}^{+},\dots,v_{d+1}^{+})$ to $(v_1,v_2,\dots,v_{k+1},v_{k+2}^{-},v_{k+3}^{-}$, $\dots,v_{d+1}^{-})$. By the second claim above, if $xv_iv_j$ is a face of $K'$, then $x\in V_{v_i}^+$ if and only if $x\in V_{v_j}^+$, for $i\neq j\in\{k+1,k+2,\dots,d+1\}$. Consequently, $v_i^+v_j^-$ cannot be an edge of $K'$. Further, if $x\neq v_i$ and $xv_j^+$ is an edge of $K'$, where $i\in\{1,2,\dots,d+1\}$ and $j\in\{k+1,k+2,\dots,d+1\}$, then $x\in V_{v_j}^+$ and hence $x\notin V_{v_j}^-$. Consequently, $xv_j^-$ cannot be an edge of $K'$. Therefore, $\psi$ is admissible for $k=-1$, and $\psi$ is $k$-simplex folding admissible for $0\leq k \leq d-2$. Moreover, $K$ is obtained from $K'$ by identifying all pairs of faces $\rho_1\leq v_1v_2\cdots v_{k+1}v_{k+2}^{+}v_{k+3}^{+}\cdots v_{d+1}^{+}$ and $\rho_2\leq v_1v_2\cdots v_{k+1}v_{k+2}^{-}v_{k+3}^{-}\cdots v_{d+1}^{-}$ such that $\psi(\rho_1)=\rho_2$, and subsequently removing the identified facet. Note that the vertices $v_{k+2},v_{k+3},\dots,v_{d+1}$ of $K$ are obtained by identifying $v_{k+2}^{+}$ with $v_{k+2}^{-}$, $v_{k+3}^{+}$ with $v_{k+3}^{-}$, and so on, up to $v_{d+1}^{+}$ with $v_{d+1}^{-}$. Therefore, $K=(K')^{\psi}$ for $k=-1$ and $K=(K')_{v_1v_2\cdots v_{k+1}}^{\psi}$ for $0\leq d-2$. It remains to prove that $K'$ is a normal $d$-pseudomanifold.

We now show that the link of every vertex of $K'$ is a normal $(d-1)$-pseudomanifold. Let $v_i$ be a vertex, where $i\in\{k+2,k+3,\dots,d+1\}$. By construction, $lk(v_i^+,K')$ is obtained from $S_{v_i}^+$ by replacing each vertex $v_j\in S_{v_i}^+$ with $v_j^+$, for $j\in\{k+2,k+3,\dots,d+1\}\setminus\{i\}$. Similarly, $lk(v_i^-,K')$ is obtained from $S_{v_i}^-$ by replacing each vertex $v_j\in S_{v_i}^-$ with $v_j^-$. Hence, both $lk(v_i^+,K')$ and $lk(v_i^-,K')$ are normal $(d-1)$-pseudomanifolds. Moreover, observe that
$lk(v_i,K)=S_{v_i}^{+}\#_{\partial(\sigma - v_i)}S_{v_i}^{-}=lk(v_i^{+},K')\#_{\partial(\sigma - v_i)}lk(v_i^{-},K')$. 

Let $y$ be a vertex of $K'$ distinct from $v_1,v_2,\dots,v_{k+1},v_{k+2}^{+},v_{k+3}^{+},\dots,v_{d+1}^{+},v_{k+2}^{-},v_{k+3}^{-},\dots,v_{d+1}^{-}$. Then $lk(y,K')$ is obtained from $lk(y,K)$ by replacing each vertex $x\in\{v_{k+2},v_{k+3},\dots,v_{d+1}\}$ with $x^+$ if $y\in S_x^+$, and with $x^-$ if $y\in S_x^-$. Hence, $lk(y,K')$ is a normal $(d-1)$-pseudomanifold.

If $k=-1$, then the link of every vertex in $K'$ is a normal $(d-1)$-pseudomanifold. Hence, by Lemma~\ref{prop:link}, $K'$ is a normal $d$-pseudomanifold. Since, by the given condition, $K$ is not separated by $\partial(\sigma)$, it follows that $K$ is obtained from $K'$ by a handle addition.

If $0\leq k\leq d-2$, it remains to prove that $lk(v_i,K')$, where $i\in\{1,2,\dots,k+1\}$, is a normal $(d-1)$-pseudomanifold. 

Let $k=0$. If $d=3$, then, by Proposition~\ref{3-dim vertex folding}, $K$ is obtained from a normal $3$-pseudomanifold by a vertex folding at $v_1$. Now, suppose that $d\geq 4$. Then $\sigma-v_1$ is a missing $(d-1)$-simplex in $lk(v_1,K)$ such that, for every vertex $x$ of $\sigma-v_1$, $lk(x,lk(v_1,K))$ is separated by the missing $(d-2)$-simplex $\sigma-xv_1$, whereas $lk(v_1,K)$ itself is not separated by $\sigma-v_1$. Therefore, by the argument in the previous paragraph, $lk(v_1,K)$ is obtained from $lk(v_1,K')$ by a handle addition. Consequently, $lk(v_1,K')$ is a normal $(d-1)$-pseudomanifold. Thus, by Lemma~\ref{prop:link}, $K'$ is a normal $d$-pseudomanifold.

Let $k=1$. If $d=3$, then, by Proposition~\ref{3-dim edge folding}, $K$ is obtained from a normal $3$-pseudomanifold by an edge folding along $v_1v_2$. Now, suppose that $d\geq 4$. Then $\sigma-v_1$ is a missing $(d-1)$-simplex in $lk(v_1,K)$ such that, for every vertex $x\neq v_2$ of $\sigma-v_1$, $lk(x,lk(v_1,K))$ is separated by the missing $(d-2)$-simplex $\sigma-xv_1$, whereas $lk(v_2,lk(v_1,K))$ is not separated by the missing $(d-2)$-simplex $\sigma-v_1v_2$. Therefore, $lk(v_1,K)$ is obtained from $lk(v_1,K')$ by a vertex folding. Consequently, $lk(v_1,K')$ is a normal $(d-1)$-pseudomanifold. By a similar argument, $lk(v_2,K')$ is also a normal $(d-1)$-pseudomanifold. Thus, by Lemma~\ref{prop:link}, $K'$ is a normal $d$-pseudomanifold.

We now proceed by induction. Let $k\geq 2$ and $d\geq k+2\geq 4$. For each $v_i\in\{v_1,v_2,\dots,v_{k+1}\}$, the simplex $\sigma-v_i$ is a missing $(d-1)$-simplex in $lk(v_i,K)$ such that, for every vertex $x\in\{v_{k+2},v_{k+3},\dots,v_{d+1}\}$, the link $lk(x,lk(v_i,K))$ is separated by the missing $(d-2)$-simplex $\sigma-xv_i$. If $d\geq k+3$, then $\partial(v_{k+2}v_{k+3}\cdots v_{d+1})$ does not separate $lk(v_1v_2\cdots v_{k+1}-v_i,lk(v_i,K))$. Therefore, by induction, $lk(v_i,K)$ is obtained from $lk(v_i,K')$ by an $(k-1)$-simplex folding along the $(d-1)$-simplex $v_1v_2\cdots v_{k+1}-v_i$. Now suppose that $d=k+2$. For $i_1,i_2,\dots,i_{k-1}\in\{1,2,\dots,k+1\}\setminus\{i\}$, a sufficiently small neighbourhood of $|\partial(\sigma-v_iv_{i_1}v_{i_2}\cdots v_{i_{k-1}})|$ in $|lk(v_{i_1}v_{i_2}\cdots v_{i_{k-1}},lk(v_i,K))|$ is a M\"obius strip. Hence, by induction, $lk(v_i,K)$ is obtained from $lk(v_i,K')$ by an $(k-1)$-simplex folding along the $(d-1)$-simplex $v_1v_2\cdots v_{k+1}-v_i$. By a similar argument, $lk(v_j,K')$ is also a normal $(d-1)$-pseudomanifold for every $j\in\{1,2,\dots,k+1\}\setminus\{i\}$. Thus, by Lemma~\ref{prop:link}, $K'$ is a normal $d$-pseudomanifold.
\end{proof}

\begin{corollary}\label{d-dim connected cum}
Let $K$ be a normal $d$-pseudomanifold and $\sigma$ be a missing $d$-simplex in $K$. If for every vertex $x$ in $\sigma$, $\partial(\sigma-x)$ separates $lk (x,K)$, then $K$ is formed using a handle addition or a connected sum.   
\end{corollary}

\begin{proof}
If $K=K_1\#_{\partial(\sigma)}K_2$, then the result follows. Otherwise, if $\partial(\sigma)$ does not separate $K$, then, by Lemma~\ref{d-dim k-simplex folding}, applied to the case $k=-1$, $K$ is obtained by a handle addition. 
\end{proof}

\begin{lemma}\label{3-dim and g2=3}
Let $\Delta$ be a normal $3$-pseudomanifold with $g_2(\Delta)=3$, and let $\sigma=v_1v_2v_3v_4$ be a missing facet of $\Delta$. Suppose that, for each $x\in\{v_2,v_3,v_4\}$, the complex $\partial(\sigma-x)$ separates $lk(x,\Delta)$ into two summands. Then $\Delta$ can be written as $\Delta=\Delta_1\# \Delta_2$. Moreover, if $\Delta$ is not a triangulation of $\mathbb{S}^3$, then $\Delta_2$ is a stacked sphere.
\end{lemma}

\begin{proof}
Suppose that, in the missing simplex $\sigma$, for each $x\in V(\sigma-v_1)$, the boundary complex $\partial(\sigma-x)$ separates $lk(x,\Delta)$ into two summands. Then, using Corollary~\ref{d-dim connected cum} and Proposition~\ref{3-dim vertex folding}, we can conclude that $\Delta$ is obtained either by a vertex folding of a normal $3$-pseudomanifold, or by a handle addition of a normal $3$-pseudomanifold, or as a connected sum of two normal $3$-pseudomanifolds. If $\Delta$ is obtained by a vertex folding of a normal $3$-pseudomanifold $\Delta_1$, then $g_2(\Delta_1)=g_2(\Delta)-6$. Since $g_2(\Delta)=3$, it follows that $g_2(\Delta_1)<0$, which is a contradiction. Also, if $\Delta$ is obtained by a handle addition of a normal $3$-pseudomanifold $\Delta_2$, then $g_2(\Delta_2)<0$, which again leads to a contradiction. Therefore, $\Delta$ is obtained as a connected sum of two normal $3$-pseudomanifolds.
\end{proof}

\section{\texorpdfstring{Normal $4$-pseudomanifold with singular vertices}{Normal 4-pseudomanifold with singular vertices}}\label{Characterization}

Let $\Delta$ be a normal $4$-pseudomanifold with singular vertices satisfying $g_2(\Delta)=3$. Combining Proposition \ref{result on g_2=3 in dim 3} and Proposition \ref{g2 of link is bounded by g2 of complex}, the link of every vertex is either a triangulation of the $3$-sphere, a one-vertex suspension of a triangulation of $\mathbb{RP}^2$ at a cone point, or a facet subdivision of such a suspension. Therefore, the link of every \emph{singular vertex} in $\Delta$ is either a one-vertex suspension of a triangulation of $\mathbb{RP}^2$ at a cone point or a facet subdivision thereof. Henceforth, by a \emph{singular vertex} of $\Delta$, we mean a vertex $v\in V(\Delta)$ whose geometric link satisfies $|lk(v,\Delta)|\cong \Sigma(\mathbb{RP}^2)$. Moreover, whenever we refer to a one-vertex suspension of a triangulation of $\mathbb{RP}^2$, we mean that the suspension is performed at a cone vertex of the triangulation of $\mathbb{RP}^{2}$. Applying Proposition~\ref{link with g_2 and g_3} with $d=4$ and $k=2$, we obtain
\begin{equation}\label{link with g_2 and g_3 for d=4}
    \sum_{v\in V(\Delta)} g_2(lk(v,\Delta))=3g_3(\Delta) + 4g_2(\Delta).
\end{equation}

Moreover, by [\cite{Swartz11}, Corollary~1.8], the condition $g_2=3$ implies that $g_3\leq 4$. Combining this bound with Equation~\ref{link with g_2 and g_3 for d=4}, we conclude that the possible numbers of singular vertices of $\Delta$ are $1, 2, 3, 4, 5, 6, 7,$ and $8$.

\begin{lemma}\label{containing no 1 and 2 singular vertex}
Let $\Delta$ be a normal $4$-pseudomanifold with $g_2(\Delta)=3$. If $\Delta$ contains a singular vertex, then $\Delta$ has at least three singular vertices.
\end{lemma}

\begin{proof}
Suppose that $\Delta$ is a normal $4$-pseudomanifold containing a singular vertex, say $a$, with $g_2(\Delta)=3$. By the above discussion, $lk(a,\Delta)$ is either a one-vertex suspension of a triangulation of $\mathbb{RP}^{2}$ or a facet subdivision of such a complex. In either case, $lk(a,\Delta)$ has exactly two singular vertices. Hence, these two vertices are also singular vertices of $\Delta$, in addition to $a$. Therefore, $\Delta$ has at least three singular vertices.
\end{proof}

Therefore, by Lemma~\ref{containing no 1 and 2 singular vertex}, we conclude that if $\Delta$ is a normal $4$-pseudomanifold with $g_2(\Delta)=3$ and $\Delta$ has singular vertices, then $\Delta$ has at least $3$ and at most $8$ singular vertices.

\begin{lemma}\label{no connected-sum decomposition}
Let $\Delta$ be a normal $d$-pseudomanifold with $m$ singular vertices and $g_2(\Delta)=3$. If $\Delta$ admits a connected-sum decomposition, then there exist normal $d$-pseudomanifolds $\Delta_1$ and $\Delta_2$ such that $\Delta=\Delta_1\#\Delta_2$, where one of the $\Delta_i$, for $i\in\{1,2\}$, contains all the singular vertices of $\Delta$, satisfies $g_2(\Delta_i)=3$, and admits no further connected-sum decomposition. Furthermore, $\Delta$ is obtained from $\Delta_i$ by facet subdivisions.
\end{lemma}

\begin{proof}
Suppose that $\Delta=\Delta'\#\Delta''$, where $\Delta'$ contains a singular vertex. Then $g_2(\Delta')=3$, and hence $g_2(\Delta'')=0$, and $\Delta'$ contains all the singular vertices of $\Delta$. If $\Delta'$ admits a further connected-sum decomposition, we apply the same argument to the summand containing the singular vertices. Since the number of vertices strictly decreases at each step, the process terminates. Thus, we obtain $\Delta=\Delta_1\#\Delta_2$, w.l.o.g., where $g_2(\Delta_1)=3$, $\Delta_1$ contains all the singular vertices of $\Delta$, and $\Delta_1$ does not admit any further connected-sum decomposition. Since $g_2(\Delta_2)=0$, it follows from Proposition \ref{g_2=0} that $\Delta_2$ is a stacked sphere. Therefore, $\Delta$ is obtained from $\Delta_1$ by facet subdivisions.
\end{proof}

\begin{lemma}\label{cycle containing m singular vertices}
Let $\Delta$ be a normal $4$-pseudomanifold with $g_2(\Delta)=3$. Then the graph induced by the singular vertices of $\Delta$ is complete. Moreover, if $\Delta$ has $n$ singular vertices, where $n\in\{3,4,5\}$, then there exists an $n$-cycle containing all the singular vertices such that the link of each edge of the cycle is a triangulation of $\mathbb{RP}^{2}$, while the links of all remaining edges are triangulations of $\mathbb{S}^{2}$. Furthermore, if $\Delta$ has $m$ singular vertices, where $m\in\{6,7,8\}$, then either there exists an $m$-cycle containing all the singular vertices, or there exist two cycles of lengths $m_1$ and $m_2$, with $m_1+m_2=m$, whose union contains all the singular vertices. In either case, the link of each edge belonging to these cycles is a triangulation of $\mathbb{RP}^{2}$, while the links of all remaining edges are triangulations of $\mathbb{S}^{2}$.
\end{lemma}

\begin{proof}
Suppose that $\Delta$ is a normal $4$-pseudomanifold with $g_2(\Delta)=3$ containing $s$ singular vertices, where $s\in\{3,4,5,6,7,8\}$, say $v_1,v_2,\dots,v_s$. As discussed above, for each singular vertex $v_i$, where $i\in \{1,2,\dots,s\}$, $lk(v_i,\Delta)$ is either a one-vertex suspension of a triangulation of $\mathbb{RP}^{2}$ or a facet subdivision thereof. By Proposition~\ref{vertex outside star}, every singular vertex is connected by an edge to every other singular vertex. Hence, the graph, i.e., $Skel_1(\Delta[\{v_1,v_2,\dots,v_s\}])$, induced by the singular vertices is complete.

Now suppose that $\Delta$ has exactly three singular vertices, say $v_1$, $v_2$, and $v_3$. Since the link of each singular vertex contains precisely two singular vertices, the singular vertices of $lk(v_1,\Delta)$ are $v_2$ and $v_3$, those of $lk(v_2,\Delta)$ are $v_1$ and $v_3$, and those of $lk(v_3,\Delta)$ are $v_1$ and $v_2$. Hence, $C_3=(v_1,v_2,v_3,v_1)$ forms a $3$-cycle in $\Delta$ such that the link of each edge of the cycle is a triangulation of $\mathbb{RP}^{2}$, while the links of all remaining edges are triangulations of $\mathbb{S}^{2}$.

Now suppose that $\Delta$ contains exactly $4$ singular vertices, say $v_1$, $v_2$, $v_3$, and $v_4$. Moreover, $lk(v_1,\Delta)$ contains precisely two singular vertices, say $v_2$ and $v_4$. Similarly, $lk(v_2,\Delta)$ contains precisely two singular vertices, one of which is $v_1$. If possible, let the other singular vertex be $v_4$. Then the singular vertices of $lk(v_4,\Delta)$ would be $v_1$ and $v_2$. On the other hand, $lk(v_3,\Delta)$ also contains precisely two singular vertices. But $\Delta$ has exactly four singular vertices, namely $v_1$, $v_2$, $v_3$, and $v_4$, which leads to a contradiction. Hence, the other singular vertex of $lk(v_2,\Delta)$ must be $v_3$. Therefore, the singular vertices of $lk(v_2,\Delta)$ are $v_1$ and $v_3$. Similarly, the singular vertices of $lk(v_3,\Delta)$ are $v_2$ and $v_4$, while those of $lk(v_4,\Delta)$ are $v_1$ and $v_3$. Consider the $4$-cycle $C_4=(v_1,v_2,v_3,v_4,v_1)$ in $\Delta$. The link of each edge of $C_4$ is a triangulation of $\mathbb{RP}^{2}$, while the links of all other edges are triangulations of $\mathbb{S}^{2}$. Similarly, by applying the preceding argument, we conclude that if $\Delta$ has $5$ singular vertices, then $\Delta$ contains a $5$-cycle such that the link of each edge of the cycle is a triangulation of $\mathbb{RP}^{2}$, while the links of all other edges are triangulations of $\mathbb{S}^{2}$.

Suppose now that $\Delta$ has six singular vertices, denoted by $v_1,v_2,v_3,v_4,v_5$, and $v_6$. Let $lk(v_1,\Delta)$ contain precisely two singular vertices, say $v_2$ and $v_3$. Now, we consider the possible singular vertices of $lk(v_2,\Delta)$. One of them is $v_1$. If the other singular vertex of $lk(v_2,\Delta)$ is $v_3$, then the singular vertices of $lk(v_3,\Delta)$ must be $v_1$ and $v_2$. Hence, the cycle $C_3=(v_1,v_2,v_3,v_1)$ contains the singular vertices $v_1,v_2,v_3$ and has the property that the link of each edge of $C_3$ is a triangulation of $\mathbb{RP}^{2}$. This, in turn, forces the remaining three singular vertices $v_4,v_5,v_6$ to form another $3$-cycle with the same property. Thus, the links of the edges in these two $3$-cycles are triangulations of $\mathbb{RP}^{2}$, whereas the links of the remaining edges are triangulations of $\mathbb{S}^{2}$. In particular, $m_1=m_2=3$. On the other hand, suppose that the second singular vertex of $lk(v_2,\Delta)$ is not $v_3$. Without loss of generality, let it be $v_4$. Then the singular vertices of $lk(v_4,\Delta)$ cannot include $v_3$, since $lk(v_5,\Delta)$ must also contain precisely two singular vertices. However, $\Delta$ has only six singular vertices, namely $v_1,\ldots,v_6$, leading to a contradiction. Therefore, the singular vertices are forced to form a $6$-cycle $C_6=(v_1, v_2, v_4, v_5, v_6, v_3, v_1)$ containing all six singular vertices, such that the link of every edge of $C_6$ is a triangulation of $\mathbb{RP}^{2}$, while the links of all remaining edges are triangulations of $\mathbb{S}^{2}$.

Similarly, by applying the same argument, if $\Delta$ has $m$ singular vertices, where $m\in\{7,8\}$, then either there exists a cycle of length $m$ containing all the singular vertices, or there exist two cycles of lengths $m_1$ and $m_2$ with $m_1+m_2=m$, each containing a subset of the singular vertices. In either case, the link of every edge belonging to these cycles is a triangulation of $\mathbb{RP}^{2}$, while the links of all remaining edges are triangulations of $\mathbb{S}^{2}$.
\end{proof}

\begin{lemma}\label{connected sum in path}
Let $\Delta$ be a normal $4$-pseudomanifold with $g_2(\Delta)=3$. Suppose that $\sigma$ is a missing $4$-simplex of $\Delta$ and that the collection of edges of $\sigma$ whose links are triangulations of $\mathbb{RP}^{2}$ forms a path or a union of paths. Then $\Delta$ admits a connected-sum decomposition $\Delta=\Delta_1\#\Delta_2$, where $\Delta_2$ is a stacked sphere.
\end{lemma}

\begin{proof}
Suppose that the collection of edges of the missing simplex $\sigma$ whose links are triangulations of $\mathbb{RP}^{2}$ forms a path $P_k=(v_1,v_2,\dots,v_{k+1})$, where the $v_i$'s are singular vertices of $\Delta$ contained in $\sigma$. Now consider the subcomplex $lk(v_1,\Delta)$. Then $\sigma_{v_1}=\sigma-v_1$ forms a missing $3$-simplex in $lk(v_1,\Delta)$. Moreover, for each $x\in V(\sigma_{v_1}-v_2)$, $lk(x,lk(v_1,\Delta))$ is separated into two summands by $\partial(\sigma_{v_1}-x)$. Therefore, by Lemma~\ref{3-dim and g2=3}, $lk(v_1,\Delta)$ is separated into two summands by $\partial(\sigma-v_1)$. Next, consider $lk(v_2,\Delta)$ and set $\sigma_{v_2}=\sigma-v_2$. Then $lk(v_1,lk(v_2,\Delta))$ is separated by $\partial(\sigma_{v_2}-v_1)$. Moreover, for each $x\in V(\sigma_{v_2}-v_3)$, $lk(x,lk(v_2,\Delta))$ is separated by $\partial(\sigma_{v_2}-x)$. Applying Lemma~\ref{3-dim and g2=3} again, we conclude that $\partial(\sigma-v_2)$ separates $lk(v_2,\Delta)$ into two summands. Continuing along the vertices of the path $P_k$, we conclude that, for each $x\in V(P_k)$, $lk(x,\Delta)$ is separated into two summands by $\partial(\sigma-x)$. Hence, for each $y\in V(\sigma)$, $lk(y,\Delta)$ is separated into two summands by $\partial(\sigma-y)$. Therefore, by Corollary~\ref{d-dim connected cum}, $\Delta$ is obtained either by handle addition from a normal $4$-pseudomanifold or as a connected sum of two normal $4$-pseudomanifolds. If $\Delta$ is obtained by handle addition from a normal $4$-pseudomanifold $\Delta'$, then $g_2(\Delta')<0$, which is a contradiction. Therefore, $\Delta$ is obtained as a connected sum of two normal $4$-pseudomanifolds, say $\Delta=\Delta_1\#\Delta_2$. If $\Delta_1$ contains a singular vertex, then $g_2(\Delta_1)=3$, and hence $g_2(\Delta_2)=0$, so $\Delta_2$ is a stacked sphere. A similar argument holds for a union of paths.
\end{proof}

\begin{lemma}\label{connected sum in cycle}
Let $\Delta$ be a normal $4$-pseudomanifold with $g_2(\Delta)=3$. Suppose that $\sigma$ is a missing $4$-simplex of $\Delta$ and that the collection of edges of $\sigma$ whose links are triangulations of $\mathbb{RP}^{2}$ forms a cycle. If there exists a vertex $v$ in this cycle such that the complex $\partial(\sigma-v)$ separates $lk(v,\Delta)$ into two summands, then $\Delta$ admits a connected-sum decomposition $\Delta=\Delta_1\#\Delta_2$, where $\Delta_2$ is a stacked sphere.
\end{lemma}

\begin{proof}
Suppose that $\sigma$ is a missing $4$-simplex of $\Delta$ and that the edges of $\sigma$ whose links are triangulations of $\mathbb{RP}^{2}$ form a cycle $C_k=(v_1,v_2,\ldots,v_k)$, where the $v_i$'s are singular vertices of $\Delta$. Assume further that $lk(v_1,\Delta)$ is separated into two summands by $\partial(\sigma-v_1)$. Then, by an argument similar to that used in the proof of Lemma~\ref{connected sum in path}, $\Delta$ can be expressed as a connected sum of two normal $4$-pseudomanifolds, say $\Delta=\Delta_1\#\Delta_2$. If $\Delta_1$ contains a singular vertex, then $g_2(\Delta_1)=3$, and hence $g_2(\Delta_2)=0$, so $\Delta_2$ is a stacked sphere.
\end{proof}
\begin{lemma}\label{connected sum one edge in cycle is separated}
Let $\Delta$ be a normal $4$-pseudomanifold with $g_2(\Delta)=3$. Suppose that $\sigma$ is a missing $4$-simplex of $\Delta$ and that the edges of $\sigma$ whose links are triangulations of $\mathbb{RP}^{2}$ form a cycle $C$. If there exists an edge $e$ of $C$ such that $lk(e,\Delta)$ is separated by $\partial(\sigma-e)$, then $\Delta$ admits a connected-sum decomposition $\Delta=\Delta_1\#\Delta_2$, where $\Delta_2$ is a stacked $4$-sphere.
\end{lemma}

\begin{proof}
Let $C=(v_1,v_2,\ldots,v_k,v_1)$ be the cycle formed by the edges of $\sigma$ whose links are triangulations of $\mathbb{RP}^{2}$, where the $v_i$'s are singular vertices of $\Delta$. Assume further that there exists an edge $e=v_1v_2$ of $C$ such that $lk(v_1v_2,\Delta)$ is separated by $\partial(\sigma-v_1v_2)$. Consider $lk(v_1,\Delta)$ and set $\sigma_{v_1}=\sigma-v_1$. Then $\sigma_{v_1}$ is a missing $3$-simplex in $lk(v_1,\Delta)$, and $lk(v_2,lk(v_1,\Delta))$ is separated by $\partial(\sigma_{v_1}-v_2)$. Consequently, for each $x\in V(\sigma_{v_1}-v_k)$, $lk(x,lk(v_1,\Delta))$ is separated by $\partial(\sigma_{v_1}-x)$. Therefore, by Lemma~\ref{3-dim and g2=3}, $lk(v_1,\Delta)$ is separated into two summands by $\partial(\sigma-v_1)$. Now the result follows from Lemma~\ref{connected sum in cycle}.
\end{proof}

\begin{lemma}\label{Reduced connected sum 1}
Let $\Delta$ be a normal $4$-pseudomanifold with $g_2(\Delta)=3$ and with $m$ singular vertices. Suppose that the edges whose links are triangulations of $\mathbb{RP}^{2}$ form an $m$-cycle. Then $\Delta$ can be obtained from a normal $4$-pseudomanifold $\Delta'$ by a sequence of facet subdivisions, where the link of each singular vertex of $\Delta'$ is a one-vertex suspension of a triangulation of $\mathbb{RP}^{2}$.
\end{lemma}

\begin{proof}
Suppose that the link of a singular vertex, say $v_1$, is a facet subdivision of the one-vertex suspension of a triangulation of $\mathbb{RP}^{2}$. Then $lk(v_1,\Delta)$ contains a missing $3$-simplex, say $\tau$. If $\tau\notin\Delta$, then, by Lemma~\ref{addition of a missing simplex}, there exists a normal $4$-pseudomanifold $\Delta'$ such that $g_2(\Delta')=g_2(\Delta)-1=2$. This contradicts Proposition~\ref{g2 of link is bounded by g2 of complex}, since $\Delta'$ contains a singular vertex whose link has $g_2=3$. Hence, $\tau\in\Delta$, and consequently, $\sigma=v_1\star\tau$ is a missing $4$-simplex in $\Delta$. Since $lk(v_1,\Delta)$ is separated by the complex $\partial(\sigma-v_1)$, it follows from Lemmas~\ref{connected sum in path}, \ref{connected sum in cycle}, and \ref{connected sum one edge in cycle is separated} that $\Delta$ admits a connected-sum decomposition $\Delta=\Delta_1\#\Delta_2$, where $\Delta_2$ is a stacked $4$-sphere. Repeating this argument finitely many times, we obtain a complex $\Delta'$ such that the link of each singular vertex of $\Delta'$ is a one-vertex suspension of a triangulation of $\mathbb{RP}^{2}$. Thus, $\Delta=\Delta'\#\Delta''$, where $\Delta''$ is a stacked $4$-sphere. In particular, $\Delta$ is obtained from $\Delta'$ by a finite sequence of facet subdivisions.
\end{proof}

\begin{lemma}\label{double fold suspension from 3-cycle}
Let $\Delta$ be a normal $4$-pseudomanifold with $g_2(\Delta)=3$. Suppose that three singular vertices induce a $3$-cycle such that the link of each vertex in this cycle is a one-vertex suspension of a triangulation of $\mathbb{RP}^{2}$, and the link of each edge in the cycle is a triangulation of $\mathbb{RP}^{2}$. Then $\Delta$ is a double-fold suspension of a triangulation of $\mathbb{RP}^{2}$.
\end{lemma}

\begin{proof}
Suppose that the three singular vertices of $\Delta$ are $a, b,$ and $c$. Since $lk(a,\Delta)$ is the one-vertex suspension of a triangulation of $\mathbb{RP}^2$, $lk(a,\Delta)$ has exactly two singular vertices. These must be $b$ and $c$. Hence, the edge $bc$ belongs to $lk(a,\Delta)$, and consequently, the triangle $abc$ is a face of $\Delta$. Similarly, the singular vertices of $lk(b,\Delta)$ are $a$ and $c$, while those of $lk(c,\Delta)$ are $a$ and $b$. We now show that the underlying triangulation of $\mathbb{RP}^2$ is the isomorphic for the links of all three singular vertices. Let $K_1$ be the base triangulation of $\mathbb{RP}^2$ of $lk(a,\Delta)$. Since $lk(a,\Delta)$ is a one-vertex suspension of a triangulation of $\mathbb{RP}^2$, $lk(ab,\Delta)$ is isomorphic to $lk(ac,\Delta)$, and both are isomorphic to $K_1$, where the vertex $c$ in $lk(ab,\Delta)$ corresponds to the vertex $b$ in $lk(ac,\Delta)$, and all other vertices remain unchanged. Similarly, since $lk(b,\Delta)$ is a one-vertex suspension of a triangulation of $\mathbb{RP}^2$ with singular vertices $a$ and $c$, we have $lk(ba,\Delta)$ is isomorphic to $lk(bc,\Delta)$, where the vertex $c$ in $lk(ba,\Delta)$ corresponds to $a$ in $lk(bc,\Delta)$ and all other vertices are remain unchanged. Similarly, for $lk(c,\Delta)$ also. Thus, the base triangulation of $\mathbb{RP}^2$ is isomorphic for the links of $a$, $b$, and $c$, where the vertex $c$ in $lk(ab,\Delta)$ corresponds to the vertex $b$ in $lk(ac,\Delta)$ and the vertex $b$ in $lk(ac,\Delta)$ corresponds to the vertex $a$ in $lk(bc,\Delta)$ and the vertex $a$ in $lk(bc,\Delta)$ corresponds to the vertex $c$ in $lk(ab,\Delta)$, while other vertices remain unchanged.

We next show that $lk(b,\Delta)$ is isomorphic to $lk(a,\Delta)$, where the vertex $a$ in $lk(b,\Delta)$ corresponds to the vertex $b$ in $lk(a,\Delta)$. Let $wxyz$ be a facet of $lk(a,\Delta)$ that contain the vertex $b$, then we are done. Suppose let $wxyz$ be a facet of $lk(a,\Delta)$ that does not contain the vertex $b$. We shall prove that $wxyz \in lk(b,\Delta)$. Since $lk(a,\Delta)$ is the one-vertex suspension of triangulation of  $\mathbb{RP}^2$, then every facet contains either $b$, or $c$, or the edge $bc$. As $wxyz$ does not contain $b$, it follows that one of its vertices must be $c$. Without loss of generality, assume that $w=c$. Then the tetrahedron $axyz$ is a facet of $lk(c,\Delta)$. Since $lk(c,\Delta)$ is also one-vertex suspension of triangulation of $\mathbb{RP}^2$, where $a$ and $b$ are its singular vertices, it follows that $bxyz$ is also a facet of $lk(c,\Delta)$. Therefore, $cxyz$ is a facet of $lk(b,\Delta)$, which implies that $wxyz$ is a facet of $lk(b,\Delta)$. Therefore, if $lk(a,\Delta)=K,$ then $\Delta$ is one vertex suspension of normal $3$-pseudomanifold $K$ with respect to $b$. Hence, $\Delta$ is a double-fold suspension of a triangulation of $\mathbb{RP}^{2}$.
\end{proof}

\begin{lemma}\label{cycle of singular vertices}
Let $\Delta$ be a normal $4$-pseudomanifold with $g_2(\Delta)=3$. Suppose that four singular vertices induce a $4$-cycle $C_4=(a,b,c,d,a)$ such that the link of each vertex in this cycle is a one-vertex suspension of a triangulation of $\mathbb{RP}^{2}$, and the link of each edge in the cycle is a triangulation of $\mathbb{RP}^{2}$. Then, the following conditions hold:
\begin{itemize}
    \item $lk(ab,\Delta)$ is isomorphic to $lk(bc,\Delta)$, where the vertex $c$ in $lk(ab,\Delta)$ corresponds to the vertex $a$ in $lk(bc,\Delta)$, while all other vertices remain unchanged.
    \item $lk(bc,\Delta)$ is isomorphic to $lk(cd,\Delta)$, where the vertex $d$ in $lk(bc,\Delta)$ corresponds to the vertex $b$ in $lk(cd,\Delta)$, while all other vertices remain unchanged.
    \item $lk(cd,\Delta)$ is isomorphic to $lk(ad,\Delta)$, where the vertex $a$ in $lk(cd,\Delta)$ corresponds to the vertex $c$ in $lk(ad,\Delta)$, while all other vertices remain unchanged.
    \item $lk(ad,\Delta)$ is isomorphic to $lk(ab,\Delta)$, where the vertex $b$ in $lk(ad,\Delta)$ corresponds to the vertex $d$ in $lk(ab,\Delta)$, while all other vertices remain unchanged.
\end{itemize}
\end{lemma}

\begin{proof}
Here, $a$, $b$, $c$, and $d$ are the four singular vertices of $\Delta$. Now $lk(a,\Delta)$ contains two singular vertices, say $b$ and $d$. Therefore, $lk(ab,\Delta)$ is isomorphic to $lk(ad,\Delta)$, where the vertex $d$ in $lk(ab,\Delta)$ corresponds to the vertex $b$ in $lk(ad,\Delta)$, while all other vertices remain unchanged. Moreover, considering $lk(b,\Delta)$, we obtain that $lk(ba,\Delta)$ is isomorphic to $lk(bc,\Delta)$, where the vertex $c$ in $lk(ba,\Delta)$ corresponds to the vertex $a$ in $lk(bc,\Delta)$. Similarly, by considering $lk(c,\Delta)$, we obtain that $lk(bc,\Delta)$ is isomorphic to $lk(cd,\Delta)$, where the vertex $d$ in $lk(bc,\Delta)$ corresponds to the vertex $b$ in $lk(cd,\Delta)$, while all other vertices remain unchanged. Likewise, by considering $lk(d,\Delta)$, we have that $lk(ad,\Delta)$ is isomorphic to $lk(cd,\Delta)$, where the vertex $c$ in $lk(ad,\Delta)$ corresponds to the vertex $a$ in $lk(cd,\Delta)$, while all other vertices remain unchanged. Therefore, the singular vertices $a,b,c,d$ form the $4$-cycle $C_4=(a,b,c,d,a)$, such that the link of every edge of $C_4$ is a triangulation of $\mathbb{RP}^{2}$ and satisfies the conditions described above.
\end{proof}

\begin{lemma}\label{double fold suspension from 4 cycle}
Let $\Delta$ be a normal $4$-pseudomanifold with $g_2(\Delta)=3$. Suppose that four singular vertices induce a $4$-cycle $C_4=(a,b,c,d,a)$ such that the link of each vertex in this cycle is a one-vertex suspension of a triangulation of $\mathbb{RP}^{2}$, and the link of each edge in the cycle is a triangulation of $\mathbb{RP}^{2}$. Then $\Delta$ is a double-fold suspension of a triangulation of $\mathbb{RP}^{2}$.
\end{lemma}

\begin{proof}
We want to prove that $lk(a,\Delta)$ is isomorphic to $lk(c,\Delta)$, where the vertex $c$ in $lk(a,\Delta)$ corresponds to $a$ in $lk(c,\Delta)$, while all other vertices remain unchanged. Since $lk(a,\Delta)$ is the one-vertex suspension of a triangulation of $\mathbb{RP}^{2}$, and its singular vertices are $b$ and $d$, every facet of $lk(a,\Delta)$ contains either $b,d,$ or the edge $bd$. Suppose first that a facet contains the edge $bd$, say $bdxy\in lk(a,\Delta).$ If one of $x$ and $y$ is $c$, say $x=c$, then $abdy \in lk(c,\Delta)$. If none of them is $c$, then $bxy\in lk(ad,\Delta)$. By Lemma~\ref{cycle of singular vertices}, $lk(ad,\Delta)$ is isomorphic to $lk(dc,\Delta),$ where the vertex $c$ in $lk(ad,\Delta)$ corresponds to the vertex $a$ in $lk(dc,\Delta)$, while the remaining vertices are unchanged. Hence, $bxy\in lk(dc,\Delta)$, and therefore $bdxy\in lk(c,\Delta).$ Next, suppose that a facet contains the vertex $b$, say $bxyz\in lk(a,\Delta).$ If one of $x,y,z$ is $c$, say $x=c$, then $abyz\in lk(c,\Delta)$. If none of them is $c$, then $xyz\in lk(ab,\Delta)$. Again, by Lemma~\ref{cycle of singular vertices}, $lk(ab,\Delta)$ is isomorphic to $ lk(bc,\Delta),$ where the vertex $c$ in $lk(ab,\Delta)$ corresponds to the vertex $a$ in $lk(bc,\Delta)$. It follows that $xyz\in lk(bc,\Delta)$, and hence $bxyz\in lk(c,\Delta).$ Similarly the same holds for the facet containing the vertex $d$. Thus, every facet of $lk(a,\Delta)$ that does not contain the vertex $c$ is also a facet of $lk(c,\Delta)$. Consequently, $lk(a,\Delta)$ is isomorphic to $lk(c,\Delta),$ where the vertex of $c$ in $lk(a,\Delta)$ corresponds to the vertex $c$ in $lk(a,\Delta)$. Therefore, if $lk(a,\Delta)=K$, then $\Delta$ is one vertex suspension of normal $3$-pseudomanifold $K$ with respect to $c$. Thus, $\Delta$ is a double-fold suspension of triangulation of $\mathbb{RP}^{2}$.
\end{proof}

\begin{theorem}\label{3-4-singularity}
Let $\Delta$ be a normal $4$-pseudomanifold with $g_2(\Delta)=3$ and exactly three or four singular vertices. Then $\Delta$ is obtained from a double-fold suspension of a triangulation of $\mathbb{RP}^2$ by a finite sequence of facet subdivisions. If $\Delta$ has exactly three singular vertices, the first suspension is performed at a cone vertex and the second at a singular cone vertex. If $\Delta$ has exactly four singular vertices, the first suspension is performed at a cone vertex and the second at a nonsingular cone vertex.
\end{theorem}
\begin{proof}
Let $\Delta$ have $m$ singular vertices, where $m=3$ or $4$. By Lemma~\ref{cycle containing m singular vertices}, $\Delta$ contains an $m$-cycle $C_m$ such that the link of each edge of $C_m$ is a triangulation of $\mathbb{RP}^{2}$. By Lemma~\ref{Reduced connected sum 1}, $\Delta$ is obtained from a normal $4$-pseudomanifold $\Delta'$ by a finite sequence of facet subdivisions, where the link of each singular vertex of $\Delta'$ is a one-vertex suspension of a triangulation of $\mathbb{RP}^{2}$. It follows from Lemmas~\ref{double fold suspension from 3-cycle} and~\ref{double fold suspension from 4 cycle} that $\Delta'$ is a double-fold suspension of a triangulation of $\mathbb{RP}^{2}$. Moreover, the constructions in these lemmas show that, when $\Delta$ has exactly three singular vertices, the first suspension is performed at a cone vertex and the second at a singular cone vertex, whereas, when $\Delta$ has exactly four singular vertices, the first suspension is performed at a cone vertex and the second at a nonsingular cone vertex. This completes the proof.
\end{proof}

\begin{lemma}\label{4-dim and g2=3}
Let $\Delta$ be a normal $4$-pseudomanifold with $g_2(\Delta)=3$ and at least four singular vertices. Let $\sigma=v_1v_2v_3v_4v_5$ be a missing facet of $\Delta$. Suppose that, for each $x\in\{v_4,v_5\}$, the complex $\partial(\sigma-x)$ separates $lk(x,\Delta)$ into two summands. Then $\Delta$ admits a connected-sum decomposition $\Delta=\Delta_1\# \Delta_2$, where $\Delta_2$ is a stacked sphere.
\end{lemma}

\begin{proof}
Suppose that $\sigma=v_1v_2v_3v_4v_5$ is a missing facet of $\Delta$ such that for each $x\in\{v_4,v_5\}$, the complex $\partial(\sigma-x)$ separates $lk(x,\Delta)$ into two summands. If possible, suppose that $\Delta$ does not admit a connected-sum decomposition. Then by Lemma \ref{connected sum one edge in cycle is separated}, $lk(v_1v_2,K)$, $lk(v_2v_3,K)$, and $lk(v_1v_3,K)$ are not separated by the boundary of the corresponding remaining missing simplex, and hence a small neighbourhood of the boundary of the corresponding remaining missing simplex is a M\"obius strip in $\vert{}lk(v_iv_j,K)\vert{}$, where $i,j \in \{1,2,3\}$. Therefore, by Lemma~\ref{d-dim k-simplex folding}, $\Delta$ is obtained from a normal $4$-pseudomanifold $\Delta_1$ by a triangle folding along the triangle determined by the $3$-cycle. Then, $g_2(\Delta_1)=g_2(\Delta)-3=0$, but $\Delta_1$ still contains at least one singular vertex, which is a contradiction. This completes the proof.
\end{proof}

\begin{lemma}\label{Reduced connected sum 2}
There does not exist a normal $4$-pseudomanifold $\Delta$ with
$g_2(\Delta)=3$ and $m$ singular vertices such that the edges
whose links are triangulations of $\mathbb{RP}^{2}$ form two
disjoint cycles of lengths $m_1$ and $m_2$, where
$m_1+m_2=m= 6$ or $7$. 
\end{lemma}
\begin{proof}
Suppose, for a contradiction, that such a complex $\Delta$ exists. Without loss of generality, assume that $m_1\geq m_2$. Then $m_1\in\{3,4\}$ and $m_2=3$. Let $v_1$ be a vertex of the $m_1$-cycle.
Suppose that $lk(v_1,\Delta)$ is a facet subdivision of the one-vertex suspension of a triangulation of $\mathbb{RP}^{2}$. Then, by an argument similar to the one used in the proof of Lemma~\ref{Reduced connected sum 1}, there exists a missing $4$-simplex $\sigma=v_1\star\tau$ in $\Delta$. Consequently, $lk(v_1,\Delta)$ is separated by the complex $\partial(\sigma-v_1)$.

If $\tau$ does not contain any other vertex of the $m_1$-cycle, then $\tau$ must contain a nonsingular vertex. Hence, by Lemma~\ref{4-dim and g2=3}, $\Delta$ admits a connected-sum decomposition $\Delta=\Delta_1\#\Delta_2$, where $\Delta_2$ is a stacked sphere. On the other hand, suppose that $\tau$ contains another vertex, say $v_2$, of the $m_1$-cycle. Then $lk(v_1,lk(v_2,\Delta))$ is separated by the complex $\partial(\sigma-v_1v_2)$. Moreover, there is at most one vertex $x\in V(\tau)$ for which $lk(x,lk(v_2,\Delta))$ is not separated by $\partial(\sigma-xv_2)$. Therefore, by Lemma~\ref{3-dim and g2=3}, $lk(v_2,\Delta)$ is separated by the complex $\partial(\sigma-v_2)$. It follows from Lemma~\ref{4-dim and g2=3} that $\Delta$ admits a connected-sum decomposition $\Delta=\Delta_1\#\Delta_2$, where $\Delta_2$ is a stacked sphere.

Thus, by repeating this argument a finite number of times, we obtain a connected-sum decomposition $\Delta=\Delta'\#\Delta''$, where $\Delta''$ is a stacked sphere and the link of each vertex in the $m_1$-cycle is a one-vertex suspension of a triangulation of $\mathbb{RP}^{2}$.
Since the link of each edge of the $m_1$-cycle is a triangulation of $\mathbb{RP}^{2}$, it follows from Lemmas~\ref{double fold suspension from 3-cycle} and~\ref{double fold suspension from 4 cycle} that $\Delta'$ is a double-fold suspension of a triangulation of $\mathbb{RP}^{2}$. This is a contradiction, since $\Delta'$ has at least six singular vertices.
This completes the proof.
\end{proof}

\begin{lemma}\label{5-singularity}
There does not exist a normal $4$-pseudomanifold $\Delta$ containing five singular vertices with $g_2(\Delta)=3$.
\end{lemma}

\begin{proof}
By Lemma \ref{no connected-sum decomposition}, we may assume that $\Delta$ does not admit any connected-sum decomposition. Suppose that $\Delta$ has exactly five singular vertices with $g_2(\Delta)=3$. By Lemmas~\ref{cycle containing m singular vertices} and \ref{Reduced connected sum 1}, the singular vertices of $\Delta$ form a $5$-cycle $C_5=(a,b,c,d,e,a),$ where $a,b,c,d,e$ are the singular vertices. Moreover, the link of each edge of $C_5$ is a triangulation of $\mathbb{RP}^{2}$, and the link of each singular vertex is a one-vertex suspension of a triangulation of $\mathbb{RP}^{2}$. Now, $lk(a,\Delta)$ contains two singular vertices $b$ and $e$. Therefore, $lk(ab,\Delta)$ is isomorphic to $lk(ae,\Delta)$, where the vertex $e$ in $lk(ab,\Delta)$ corresponds to the vertex $b$ in $lk(ae,\Delta)$, while all other vertices remain unchanged. Moreover, $lk(b,\Delta)$ contains precisely two singular vertices, namely $a$ and $c$. Hence, $lk(ab,\Delta)$ is isomorphic to $lk(bc,\Delta)$, where the vertex $c$ in $lk(ab,\Delta)$ corresponds to the vertex $a$ in $lk(bc,\Delta)$, keeping all other vertex are same. Continuing in the same manner, we obtain $lk(bc,\Delta)$ is isomorphic to $lk(cd,\Delta)$, where the vertex $d$ in $lk(bc,\Delta)$ corresponds to the vertex $b$ in $lk(cd,\Delta)$, with all other vertices unchanged. Similarly, $lk(cd,\Delta)$ is isomorphic to $lk(de,\Delta)$, where the vertex $e$ in $lk(cd,\Delta)$ corresponds to the vertex $c$ in $lk(de,\Delta)$, keeping all other vertex are same. And $lk(de,\Delta)$ is isomorphic to $lk(ea,\Delta)$, where the vertex $a$ in $lk(de,\Delta)$ corresponds to the vertex $d$ in $lk(ae,\Delta)$, keeping all other vertex are same.

Therefore, in $lk(ae,\Delta)$ following the sequence of edge links around the cycle $C_5$, after one complete traversal we obtain the triangulation of $\mathbb{RP}^{2}$ in which the vertices $b,c,d$ are relabelled as $c,d,b$, respectively, while all other vertices remain unchanged. After a second traversal, these vertices are relabelled as $d,b,c$, respectively, again leaving all other vertices unchanged. After a third traversal, the original labelling is recovered. Thus, after three complete traversals of the cycle $C_5$, we return to the initial triangulation of $\mathbb{RP}^{2}$. Hence, if the triangle $xyc$ belongs to the triangulation of $\mathbb{RP}^{2}$, where $x$ and $y$ are nonsingular vertices, then the triangles $xyd$ and $xyb$ also belong to the triangulation of $\mathbb{RP}^{2}$. This is a contradiction, since the edge $xy$ would belong to three distinct triangles in the triangulation of $\mathbb{RP}^{2}$. Therefore, it suffices to show that $lk(ae,\Delta)$ contains a triangle with one vertex in ${b,c,d}$ and the other two vertices among the nonsingular vertices of $\Delta$. Indeed, if $d(s)\geq 5$ in $lk(ae,\Delta)$ for some $s\in\{b,c,d\}$, then such a triangle exists. On the other hand, suppose that $d(s)=4$ in $lk(ae,\Delta)$ for every $s\in\{b,c,d\}$ and that no such triangle exists. Then, since there is no edge in $lk(ae,\Delta)$  between any two nonsingular vertices of $\Delta$, the complex $lk(ae,\Delta)$ is necessarily a sphere of the form $\partial(bcd)\star\{x,y\}$, where $x$ and $y$ are the nonsingular vertices of $\Delta$. This contradicts the fact that $lk(ae,\Delta)$ is a triangulation of $\mathbb{RP}^2$. This completes the proof.
\end{proof}

\begin{lemma}\label{6 or 7-singularity}
There does not exist a normal $4$-pseudomanifold $\Delta$ with exactly six or seven singular vertices with $g_2=3$.
\end{lemma}

\begin{proof}
By Lemma \ref{no connected-sum decomposition}, we may assume that $\Delta$ does not admit a connected-sum decomposition. Suppose that $\Delta$ has exactly seven singular vertices with $g_2(\Delta)=3$. By Lemmas~\ref{Reduced connected sum 1} and \ref{Reduced connected sum 2}, the singular vertices of $\Delta$ form a $7$-cycle $C_7=(v_1,v_2,v_3,v_4,v_5,v_6,v_7,v_1),$ such that, for each $i\in\{1,2,\ldots,7\}$, $lk(v_i,\Delta)$ is a one-vertex suspension of a triangulation of $\mathbb{RP}^{2}$, and the link of each edge of $C_7$ is a triangulation of $\mathbb{RP}^{2}$. Moreover, the vertices of $C_7$ induce a complete graph in $\Delta$, while the link of every edge not belonging to $C_7$ is a triangulation of $\mathbb{S}^{2}$. In addition, $lk(v_1,\Delta)$ contains precisely two singular vertices, namely $v_2$ and $v_7$. Consider the edge $v_2v_7$. Let $p$ denote the degree of the edge $v_2v_7$, and let $q$ denote the degree of the edge $v_1v_2$ in $\Delta$. By Proposition~\ref{result on g_2=3 in dim 3}, $lk(v_2,\Delta)$ is obtained from a one-vertex suspension of a triangulation of $\mathbb{RP}^{2}$ with a cone vertex $v_1$ or $v_3$. Consequently, we have $q\geq p.$ Moreover, $lk(v_2v_7,\Delta)$ is a triangulation of $\mathbb{S}^{2}$. Let $\Delta'$ is obtained from $\Delta$ by subdividing the edge $v_2v_7$ with a new vertex $x_1$. Then $g_2(\Delta')=g_2(\Delta)+(p-5)$. Moreover, $lk(v_1,\Delta')$ is the suspension of a triangulation of $\mathbb{RP}^{2}$ with suspension vertices $v_2$ and $v_7$. Then, $lk(v_1,\Delta')= K \star \{v_2,v_7\}$, where $K$ is a triangulation of $\mathbb{RP}^{2}$. On the other hand, $lk(v_2,\Delta')$ is a one-vertex suspension of $\mathbb{RP}^{2}$ with singular vertices $v_1$ and $v_3$. In particular, $lk(v_2,\Delta')$ can be viewed as the one-vertex suspension of $lk(v_1,lk(v_2,\Delta'))=K$ at the vertex $v_3$, with $v_1$ serving as the new vertex. It follows that $lk(v_1,\Delta')\cap lk(v_2,\Delta')=lk(v_1v_2,\Delta')$. Now let $\Delta_1$ be obtained from $\Delta'$ by contracting the edge $v_1v_2$ to a single vertex $v$. Then $g_2(\Delta_1)=g_2(\Delta')-(q-p)$. If $q >p$, then $g_2(\Delta_1)<3$ and $\Delta_1$ still contain singular vertices, which is a contradiction. Therefore, $q=p$, and we obtain a normal $4$-pseudomanifold $\Delta_1$ with $g_2(\Delta_1)=3$ containing six singular vertices. The singular vertices of $\Delta_1$ are then $v_3,v_4,v_5,v_6,v_7$ and $v$. And these vertices form the $6$-cycle $C_6=(v,v_3,v_4,v_5,v_6,v_7,v)$ where link of each vertices are one vertex suspension of triangulation of $\mathbb{RP}^{2}$ and link of each edges of $C_6$ are triangulation of $\mathbb{RP}^{2}$.

Applying the same argument as above, we subdivide an edge whose endpoints are singular vertices in $\Delta_1$ and whose link is a triangulation of $\mathbb{S}^2$, and then contract an appropriate edge of the resulting cycle. After that, we obtain a normal $4$-pseudomanifold $\Delta_2$ with exactly five singular vertices and $g_2(\Delta_2)=3$. Therefore, by Lemma~\ref{5-singularity}, we conclude that $\Delta$ cannot have six or seven singular vertices when $g_2(\Delta)=3$.
\end{proof}

\begin{lemma}\label{non-singular vertex of deg=6}
Let $\Delta$ be a normal $4$-pseudomanifold with $g_2(\Delta)=3$ having exactly eight singular vertices and admitting no connected-sum decomposition. If $x$ is a nonsingular vertex of $\Delta$, then $d(x)=6$.
\end{lemma}

\begin{proof}
Suppose that there exists a nonsingular vertex $x\in \Delta$. Then, by Equation~\ref{link with g_2 and g_3 for d=4}, $lk(x,\Delta)$ is a stacked sphere.
If $lk(x,\Delta)=\partial\alpha$, where $\alpha$ is a $4$-simplex, then $\Delta$ is a connected sum of $\Delta'$ with the boundary of the $5$-simplex $x\star \alpha$. That is, $\Delta=\Delta'\#\partial(x\star\alpha)$, contradicting our assumption. Hence, $lk(x,\Delta)$ is not the boundary of a $4$-simplex. Therefore, $d(x)\geq 6$ for every nonsingular vertex $x\in\Delta$. If $d(x)\geq 7$, then there exists a missing $3$-simplex, say $\tau$, in $lk(x,\Delta)$ such that the edges of $\tau$ whose links are triangulations of $\mathbb{RP}^2$ form either a $3$-cycle or a path. If $\tau\notin\Delta$, then, by Lemma~\ref{addition of a missing simplex}, there exists a normal $4$-pseudomanifold $\Delta'$ such that $g_2(\Delta')\leq g_2(\Delta)-1=2$. This contradicts Proposition~\ref{g2 of link is bounded by g2 of complex}, since $\Delta'$ contains a singular vertex whose link has $g_2=3$. Therefore, $\tau \in \Delta$ and $x\star\tau$ is a missing $4$-simplex in $\Delta$ with the above condition satisfied. Then by Lemmas \ref{connected sum in path}, \ref{connected sum in cycle}, \ref{connected sum one edge in cycle is separated} and \ref{4-dim and g2=3}, we can conclude that $\Delta$ is obtained from a connected sum of two normal $4$-pseudomanifolds, which leads to a contradiction to our assumption. Therefore, $d(x)=6.$
\end{proof}

\begin{lemma}\label{8-singularity}
There does not exist a normal $4$-pseudomanifold $\Delta$ containing $8$ singular vertices with $g_2=3$.
\end{lemma}

\begin{proof} 
By Lemma \ref{no connected-sum decomposition}, we may assume that $\Delta$ does not admit any connected-sum decomposition. We first claim that $\Delta$ must contain at least one nonsingular vertex. Indeed, if every vertex of $\Delta$ were singular, then $\Delta$ would have exactly eight vertices. By Proposition \ref{max singularities d+4}, a $4$-pseudomanifold with eight vertices has at most four singular vertices, which is a contradiction. Thus, $\Delta$ contains a nonsingular vertex, say $x$. Therefore, by Lemma \ref{non-singular vertex of deg=6}, we have $d(x)=6$ for every nonsingular vertex $x\in V(\Delta)$. Let $lk(x,\Delta)=\partial(abcd)\star\partial(ef)$. Then $\sigma=xabcd$ is a missing $4$-simplex in $\Delta$. If one of the vertices in $\{a,b,c,d\}$ is nonsingular, then by Lemma \ref{4-dim and g2=3}, we can conclude that $\Delta$ admits a connected-sum decomposition into two normal $4$-pseudomanifolds, which contradicts our assumption. Thus, $a,b,c,d$ are singular vertices of $\Delta$. We claim that $e$ and $f$ are also singular vertices. Suppose, to the contrary, that one of them is a nonsingular vertex, say $e$. Then, by Lemma \ref{non-singular vertex of deg=6}, we have $d(e)=6$. Consequently, $lk(e,\Delta)=\partial(abcd)\star\partial(xg)$, where $g$ is another vertex of $\Delta$. If $g$ is nonsingular, then the same argument can be applied to $lk(g,\Delta)$. Continuing in this way, we eventually obtain a subcomplex of the form $\partial(abcd)\star P_k$, where $P_k$ is a path whose endpoints are singular vertices, while all its other vertices are nonsingular vertices of $\Delta$. Therefore, every edge of $P_k$ whose endpoints are both nonsingular vertices satisfies the link condition. Hence, by Lemma~\ref{edge expansion and edge contraction}, such an edge can be contracted to a single vertex without changing the value of $g_2$. Repeating this contraction process, we eventually obtain a nonsingular vertex $y\in V(\Delta)$ with $d(y)=6$ such that every vertex in the neighbourhood of $y$ is singular. Let $s$ denote the number of nonsingular vertices of $\Delta$. Then $f_1(\Delta)=28+6s$ and $f_0(\Delta)=8+s$. Consequently, $g_2(\Delta)=f_1(\Delta)-5f_0(\Delta)+15=3+s\geq 4$, which contradicts the assumption that $g_2(\Delta)=3$. Hence, $\Delta$ cannot have eight singular vertices.
\end{proof}

We are now ready to prove the main theorem.

\begin{maintheorem}
    Let $\Delta$ be a normal $4$-pseudomanifold with $g_2(\Delta)=3$. Then:
    \begin{itemize}
        \item if $\Delta$ contains no singular vertices, then $\Delta$ is a triangulated $4$-sphere that is a connected sum of prime triangulated $4$-spheres, where each prime triangulated $4$-sphere can be obtained from a triangulated $4$-sphere with $g_2 \leq 2$ by either an edge expansion or a bistellar $1$-move followed by an edge contraction;
        \item if $\Delta$ contains singular vertices, then $\Delta$ is obtained from a double-fold suspension of a triangulation of $\mathbb{RP}^{2}$ or its facet subdivisions, where each suspension is taken at a cone vertex.
    \end{itemize}
\end{maintheorem}

\begin{proof}
    If $\Delta$ contains no singular vertices, then the result follows from Proposition \ref{homology g_2=3}. Further, if $\Delta$ contains singular vertices, then by Lemma \ref{5-singularity}, Lemma \ref{6 or 7-singularity}, and Lemma \ref{8-singularity}, $\Delta$ contains either three or four singular vertices. Then it follows from Theorem \ref{3-4-singularity} that $\Delta$ is obtained from a double-fold suspension of a triangulation of $\mathbb{RP}^{2}$ or its facet subdivisions, where each suspension is taken at a cone vertex. This completes the proof.   
\end{proof}

\section{Future Directions}\label{Future Directions}
We conclude the paper with some open problems. Having characterized normal $4$-pseudomanifolds with $g_2=3$, it is natural to ask whether this characterization can be extended to higher dimensions.

\begin{question}
Is $\mathbb{RP}^2 \star S^{d-3}$ the only non-spherical topological type admitting a triangulation with $g_2 = 3$ among normal $d$-pseudomanifolds for $d \ge 5$?
\end{question}

In this paper, we have obtained a combinatorial characterization of normal $4$-pseudomanifolds with $g_2=3$. A natural direction for further investigation is to consider normal $4$-pseudomanifolds with slightly larger values of $g_2$.

\begin{question}
Is it possible to obtain a similar combinatorial characterization of normal $4$-pseudomanifolds with $g_2=4$ or $g_2=5$?
\end{question}

\medskip

\noindent {\bf Acknowledgement:} 
The authors also acknowledge that the free version of ChatGPT was used only for grammatical corrections for the manuscript.

\smallskip

\noindent {\bf Data availability:} The authors declare that all data supporting the findings of this study are available within the article.

\smallskip

\noindent {\bf Declarations}

\smallskip

\noindent {\bf Conflict of interest:} No potential conflict of interest was reported by the authors.

\end{document}